\documentclass[11pt,a4paper]{article}
\usepackage[T1]{fontenc}
\usepackage[margin=27mm,top=27mm,bottom=28mm,headheight=14pt,headsep=7mm]{geometry}
\usepackage{amsmath,amsthm,mathtools}
\usepackage{newtxtext,newtxmath}
\usepackage{microtype,booktabs,fancyhdr,xcolor,enumitem,fancyvrb}
\usepackage[bookmarksnumbered]{hyperref}
\usepackage[capitalize,noabbrev]{cleveref}
\definecolor{ink}{HTML}{172E45}
\definecolor{linkink}{HTML}{18566D}
\hypersetup{colorlinks=true,linkcolor=linkink,citecolor=linkink,urlcolor=linkink,
 pdfauthor={Jialin Wang and Shuijin Zhang},
 pdftitle={A Liouville theorem for the Lane--Emden system on the Heisenberg group}}
\allowdisplaybreaks[1]
\numberwithin{equation}{section}
\newtheorem{theorem}{Theorem}[section]
\newtheorem{lemma}[theorem]{Lemma}
\newtheorem{proposition}[theorem]{Proposition}

\theoremstyle{remark}
\newtheorem{remark}[theorem]{Remark}
\newcommand{\HH}{\mathbb H}
\newcommand{\RR}{\mathbb R}
\newcommand{\Zcal}{\mathcal Z}
\newcommand{\J}{\mathsf J}

\newcommand{\LL}{\mathcal L}

\newcommand{\pc}{p_{\mathrm S}}
\newcommand{\pmax}{P_{\max}}
\newcommand{\dv}{\operatorname{div}}
\newcommand{\tr}{\operatorname{tr}}
\newcommand{\dil}{\mathfrak d}
\newcommand{\dd}{\,\mathrm d}

\newcommand{\arx}[1]{\href{https://arxiv.org/abs/#1}{arXiv:#1}}
\newcommand{\journal}[3]{\emph{#1} \textbf{#2} (#3)}
\newcommand{\tsc}{{\mathcal T}}
\newcommand{\en}{{\mathcal E}}
\newcommand{\wf}{{\mathcal W}}
\newcommand{\gz}{{\mathcal Z}}
\newcommand{\dtp}{{\theta_1}}
\newcommand{\dtn}{{\theta_2}}
\newcommand{\step}[1]{\par\smallskip\noindent\textit{#1.}\enspace}
\begin{document}
\thispagestyle{plain}
\begin{center}
{\LARGE\bfseries\color{ink}A Liouville theorem for the Lane--Emden system\\[4pt]
on the high dimension Heisenberg group\par}
\medskip
{\large Shuijin Zhang$^{*}$, Jianbin Chen, Jialin Wang, Tao Zhong\par}
\begin{NoHyper}\footnotetext{\textit{2020 Mathematics Subject Classification.} Primary 35R11, 35B65. Secondary 35J61, 35J75.\par
\textit{Key words and phrases.} Lane--Emden system, Heisenberg group, Liouville theorem, horizontal Obata identity, Picone inequality.\par
$^{*}$Corresponding author: Shuijin Zhang (\href{mailto:zhangshuijin@gnnu.edu.cn}{\texttt{zhangshuijin@gnnu.edu.cn}}).}\end{NoHyper}

\end{center}
\begin{abstract}
We study the system $-\Delta_Hu=v^p$, $-\Delta_Hv=u^q$ on $\HH^n$ for
$n\ge2$, $p,q\ge1$ and $pq>1$. Let $Q=2n+2$ and $z=|p-q|/(pq-1)$.
Using a horizontal Obata identity, two weighted Picone inequalities and
interpolation, we prove that every nonnegative classical entire solution
vanishes if
\[
 \frac1{p+1}+\frac1{q+1}\ge\frac{Q-2}{Q}
      +\frac1{Q^2}\left(\frac12+2z^2+\frac{2+7z}{Q}\right).
\]
We impose no symmetry, boundedness or finite energy assumption.
\end{abstract}
\section{Introduction}\label{sec:intro}
We consider the system
\begin{equation}\label{sys}
 \begin{cases}
 -\Delta_H u=v^p & \text{in }\HH^n,\\
 -\Delta_H v=u^q & \text{in }\HH^n,\\
 u,v\ge0 & \text{in }\HH^n,
 \end{cases}
\end{equation}
where $n\ge2$, $p,q\ge1$, $pq>1$ and $(u,v)\in C^2(\HH^n)\times C^2(\HH^n)$.
The sub-Laplacian $\Delta_H$ is the sum of squares of the standard horizontal
fields specified in \cref{sec:prelim}. Write $m=2n$ for the horizontal dimension
and $Q=m+2$ for the homogeneous dimension. The question is whether the strict inequality
\begin{equation}\label{hyp}
 \frac{1}{p+1}+\frac{1}{q+1}>\frac{Q-2}{Q}
\end{equation}
forces $u=v=0$. The corresponding equality defines the critical hyperbola.
The critical hyperbola meets the diagonal at
\[
 (p,q)=(\pc,\pc),\qquad \pc=\frac{Q+2}{Q-2}=1+\frac4m .
\]
The scaling exponents for $u$ and $v$ are
\begin{equation}\label{ab}
 \alpha=\frac{2(p+1)}{pq-1},\qquad \beta=\frac{2(q+1)}{pq-1}.
\end{equation}
Indeed, $\alpha+2=p\beta$ 
and $\beta+2=q\alpha$. Consequently the two
reaction energies $u^{q+1}$ and $v^{p+1}$ both have degree
$(q+1)\alpha=(p+1)\beta=\alpha+\beta+2$ under rescaling of the solution.
The equality $\alpha+\beta+2=Q$ is equivalent to equality in \eqref{hyp}.

\subsection{The scalar equation on the Heisenberg group}
For the scalar problem $-\Delta_H w=w^s$, two distinct thresholds occur.
Birindelli, Capuzzo Dolcetta and Cutr\`i \cite{BCD} studied the nonexistence
of positive supersolutions up to $s=Q/(Q-2)$. For the equation, the natural
upper endpoint is the larger exponent $\pc$. Birindelli and Prajapat
\cite{BP} used moving planes under additional hypotheses, including cylindrical
symmetry. Xu \cite{Xu} obtained a range of exponents by a vector field
argument. Ma and Ou \cite{MO} proved the scalar Liouville theorem throughout
$1<s<\pc$ by deriving a subcritical version of the Jerison--Lee identity.
A tensor approach to the family of such identities was developed further by
Ma, Ou and Wu \cite{MOW}.

At $s=\pc$ the CR Yamabe equation admits the bubbles associated with the
sharp Sobolev inequality of Jerison and Lee \cite{JL}. Catino, Li, Monticelli
and Roncoroni \cite{CLMR} classified the positive entire solutions on $\HH^1$
without imposing a finite energy condition. A recent preprint of J.~Li
\cite{JLi} gives the corresponding classification for $n\ge2$.
Multiplying a solution by a suitable constant reconciles the different
positive normalizations of the scalar reaction in these works.

\subsection{The coupled problem}
Two difficulties arise in passing to \eqref{sys}. First, the two components
have different homogeneities if $p\ne q$. For $f=\log u$ the normalized
source $F=v^p/u$ satisfies
\begin{equation}\label{introsource}
 \nabla_H F=F(p\nabla_H\log v-\nabla_H\log u),\qquad
 TF=F(pT\log v-T\log u),
\end{equation}
where $T$ is a fixed central field. The scalar identity would express these
derivatives in terms of $f$ alone. Second, commuting horizontal derivatives
generates derivatives in the center. In particular the divergence of the
symmetrized horizontal Hessian has an extra term involving $\nabla_H Tf$.
Estimating each of these terms separately loses the small factor measuring
the distance to the critical hyperbola.

Pohozaev and V\'eron \cite{PV} studied differential inequalities on $\HH^n$.
For the unweighted two-component problem, the test-function criterion of
El Hamidi and Kirane \cite[Theorem~2.2]{EHK} gives nonexistence when
$\max\{\alpha,\beta\}\ge Q-2$. In a different direction, Kumar, Ruzhansky
and Zhang \cite{KRZ} proved Liouville theorems for cylindrical solutions of
subelliptic systems. In particular, their Lane--Emden result applies in the
individual subcritical range $1<p,q<\pc$ under cylindrical symmetry.
A cylindrical function depends on $(x,y,\tau)$ only through
$(|(x,y)|,\tau)$. Our theorem allows general angular dependence and
also treats some pairs for which $p>\pc>q$.

\subsection{Euclidean results and the choice of method}
The scalar theorem of Gidas and Spruck \cite{GS} provides the Euclidean
counterpart of the subcritical Liouville theorem. For the system in $\RR^N$,
Mitidieri \cite{Mit93} used a Rellich identity, de Figueiredo and Felmer
\cite{FF} employed moving planes, and Serrin and Zou \cite{SZ} obtained
nonexistence results with growth hypotheses. The doubling and rescaling
argument of Pol\'a\v{c}ik, Quittner and Souplet \cite{PQS} reduced the
entire problem to the bounded case and settled dimension three. Souplet
\cite{Souplet} treated dimension four and the range
$\max\{\alpha,\beta\}>N-3$ under the Euclidean subcritical condition.
For the weighted problem in three dimensions we refer to Li and Zhang
\cite{LiZhang}.

K.~Li, M.~Li and J.~Wei \cite{LLW} combined an Obata-type integral inequality,
Picone's identity and scaling. For $N\ge5$ and $p,q\ge1$ their sufficient
condition is
\[
 \frac1{p+1}+\frac1{q+1}\ge 1-\frac2N+\frac4{N^2}.
\]
Their method uses a square involving the trace-free Hessian. For the
geometric origin and the localized integral estimate see
Obata \cite{Obata} and Quittner and Souplet \cite{QS}, respectively.
Lu and Zhang \cite{LZ} obtained a disk tangent to the critical hyperbola
by constructing suitable divergence inequalities. Recent Euclidean
preprints include the weighted subcritical theorem of OpenAI \cite{Open}
and the proof by Mitidieri \cite{Mit26} using the Rellich identity and
De Giorgi--Stampacchia truncations along rays.

There are concrete obstacles to
 a direct use of these arguments on $\HH^n$.
For example, reversing $x_1$ alone changes the mixed derivative terms in
$\Delta_H$. Also the generator of group dilations is
$\Zcal=x\cdot\partial_x+y\cdot\partial_y+2\tau\partial_\tau$.
Its last term is absent from $\sum_j(x_jX_j+y_jY_j)$. A boundary estimate
involving $\Zcal u$ must therefore account for a central derivative.
The Obata approach of Li, Li and Wei admits a local adaptation. We identify
a positive linear transformation of the symmetrized Hessian whose divergence
is exactly $\nabla_H\Delta_H f$. We use this cancellation to estimate the weighted fourth powers of both horizontal gradients.

\subsection{Main result}
Define
\begin{equation}\label{simpleS}
 S_{p,q}=\frac1{p+1}+\frac1{q+1},\qquad
 z=\frac{|p-q|}{pq-1},\qquad
 c_Q(z)=\frac12+2z^2+\frac{2+7z}{Q}.
\end{equation}

\begin{theorem}[An explicit region depending on the asymmetry]\label{thmO}
Let $n\ge2$, $Q=2n+2$, $p,q\ge1$ and $pq>1$. If
\begin{equation}\label{critO}
 \boxed{\displaystyle
 \frac1{p+1}+\frac1{q+1}\ge
 \frac{Q-2}{Q}+\frac1{Q^2}
       \left(\frac12+2z^2+\frac{2+7z}{Q}\right),\qquad
 z=\frac{|p-q|}{pq-1},}
\end{equation}
then every nonnegative classical entire solution of \eqref{sys} satisfies
$u\equiv v\equiv0$. In particular the same conclusion holds whenever
\begin{equation}\label{fourQ}
 \boxed{\displaystyle
 \frac1{p+1}+\frac1{q+1}\ge\frac{Q-2}{Q}+\frac4{Q^2}.}
\end{equation}
\end{theorem}

The simpler condition \eqref{fourQ} has the same numerical form as
the Euclidean condition in \cite[Theorem~1.1]{LLW} with $N$ replaced by
$Q$. The proof on the group is given in \cref{sec:obata,sec:mass,sec:pic,sec:par}.
The finite sign check in that proof uses integer arithmetic. Its complete
implementation is included in \cref{app:code}.

The system is invariant under $(u,v,p,q)\mapsto(v,u,q,p)$. We use
$p\ge q$ in the proofs. Then
\[
 pq-1-(p-q)=(p+1)(q-1)\ge0,\qquad 0\le z\le1 .
\]
For $Q\ge6$, the chain
\begin{equation}\label{simpleproof}
 c_Q(z)\le\frac12+2+\frac{2+7}{Q}
          =\frac52+\frac9Q\le\frac52+\frac96=4
\end{equation}
shows why \eqref{fourQ} implies \eqref{critO}. Equality in the bound
$c_Q(z)\le4$ holds only for $Q=6$ and $z=1$. At $p=q>1$ the coefficient
is $1/2+2/Q$. Even this smaller positive coefficient leaves a gap to
the critical point on the diagonal.

\subsection{Strategy of proof}
For \cref{thmO} we seek a uniform bound for a weighted integral of
$u^r v^{2p}+v^s u^{2q}$ on $B_1$ for positive solutions in $B_2$.
The two weights give the summands the same scaling degree.
The horizontal Obata inequality supplies upper bounds for two gradient
integrals. Two Picone squares supply lower bounds with the roles of the
components reversed. Pure powers furnish two more endpoints for
H\"older interpolation. Multiplying the two interpolated estimates
eliminates the unknown relative sizes of the reaction integrals.
We then choose the two free coefficients and verify their strict
inequalities on the entire closed exponent boundary in \eqref{critO}.
Scaling the local bound rules out a positive entire solution.

\section{Preliminary lemmas}\label{sec:prelim}
\subsection{Coordinates, dilations and local estimates}
For $\xi=(x,y,\tau)$ and $\xi'=(x',y',\tau')$ in
$\RR^n\times\RR^n\times\RR$ our sign convention is
\[
 \xi\circ\xi'=(x+x',y+y',\tau+\tau'+2(y\cdot x'-x\cdot y')) .
\]
The left-invariant horizontal fields and the normalized central field are
\begin{equation}\label{fields}
 D_j=X_j=\partial_{x_j}+2y_j\partial_\tau,\quad
 D_{n+j}=Y_j=\partial_{y_j}-2x_j\partial_\tau,\quad
 T=-2\partial_\tau,\quad 1\le j\le n .
\end{equation}
From now on $\nabla=(D_i)_{i=1}^m$, $\Delta=\Delta_H=\sum_iD_i^2$ and
$\dv Y=\sum_i D_iY_i$ act in the horizontal directions. We use
$\nabla^l$ for the array of all ordered horizontal derivatives of length $l$.
In particular $\nabla^2 f$ need not be symmetric. With
\[
 \J=\begin{pmatrix}0&I_n\\-I_n&0\end{pmatrix}
\]
we have $\J^{\mathsf T}=-\J$, $\J^2=-I_m$, $[D_i,D_j]=2\J_{ij}T$
and $[D_i,T]=0$. Indeed $[X_i,Y_j]=-4\delta_{ij}\partial_\tau$ and
the $X_i$ commute among themselves, as do the $Y_i$.
Lebesgue measure $\dd\xi$ is Haar measure. Each $D_i$ has zero Euclidean
divergence, so $\int gD_i h=-\int hD_i g$ whenever one factor is compactly
supported. We suppress $\dd\xi$ in integrals unless otherwise indicated.

For each $i$, the chain rule gives
\[
 D_i(h\circ\dil_R)=R(D_i h)\circ\dil_R,\qquad
 \Delta(h\circ\dil_R)=R^2(\Delta h)\circ\dil_R
\]
for the dilation defined below. For example, the two terms in
$D_j(h\circ\dil_R)$ are $R(\partial_{x_j}h)\circ\dil_R$ and
$2y_jR^2(\partial_\tau h)\circ\dil_R$. Factoring out $R$ leaves
the coefficient $2Ry_j$ at the image point. For $D_{n+j}$ the same
calculation gives $-2Rx_j$ inside the parentheses.

Let $\dil_R(x,y,\tau)=(Rx,Ry,R^2\tau)$,
$\rho(\xi)=(|(x,y)|^4+\tau^2)^{1/4}$,
$d(\xi,\zeta)=\rho(\xi^{-1}\circ\zeta)$ and $B_R(\xi)=\{\zeta:d(\xi,\zeta)<R\}$.
We abbreviate $B_R(0)$ to $B_R$. The Kor\'anyi distance is left invariant
and homogeneous, $|B_R(\xi)|=|B_1|R^Q$, and closed bounded sets are compact.
We use the basic potential theory in \cite{BLU,Fol73}. In particular
$\rho^{2-Q}$ is harmonic off the origin. To see the exponent directly, put
$z_H=(x,y)$ and $h=|z_H|^4+\tau^2$. Then
\[
 \nabla h=4|z_H|^2z_H+4\tau\J z_H,\quad |\nabla h|^2=16|z_H|^2h,\quad
 \Delta h=4(m+2)|z_H|^2+8|z_H|^2=4(Q+2)|z_H|^2 .
\]
Applying the chain rule to $h^{s/4}$ gives
$\Delta \rho^s=s(s+Q-2)|z_H|^2\rho^{s-4}$.
For $0<r_1<r_2$ a smooth cutoff equal to one on $B_{r_1R}$ and
supported in $B_{r_2R}$ is obtained by composing a fixed cutoff with
$\dil_{1/R}$. Its first horizontal derivatives are bounded by $C/R$.

\begin{lemma}[Comparison and strict positivity]\label{minimum}
If $h\in C^2(\mathcal O)\cap C(\overline{\mathcal O})$ on a bounded
open set and $-\Delta h\ge0$, then $\min_{\overline{\mathcal O}}h
=\min_{\partial\mathcal O}h$. Every nonzero nonnegative solution pair
of \eqref{sys} has both components strictly positive.
\end{lemma}
\begin{proof}
For $\epsilon>0$ the function $h_\epsilon=h-\epsilon|(x,y)|^2$
satisfies $\Delta h_\epsilon\le-2m\epsilon<0$. At an interior minimum,
the second derivative along the integral curve of each $D_i$ is
nonnegative, contradicting this inequality. Thus the minimum lies on
the boundary. Uniform convergence as $\epsilon\downarrow0$ proves the
first statement. To spell out the contradiction, let $\xi_*$ be an
interior minimum of $h_\epsilon$. For each $i$, let $\gamma_i$ be the
integral curve of $D_i$ with $\gamma_i(0)=\xi_*$. The one-variable
function $s\mapsto h_\epsilon(\gamma_i(s))$ has a minimum at $s=0$, and
hence
\[
0\le \frac{\mathrm d^2}{\mathrm ds^2}h_\epsilon(\gamma_i(s))\bigg|_{s=0}
  =D_i^2h_\epsilon(\xi_*).
\]
Adding these $m$ inequalities gives $\Delta h_\epsilon(\xi_*)\ge0$,
whereas $\Delta h_\epsilon(\xi_*)\le-2m\epsilon<0$. Thus no interior
minimum exists. Since $\overline{\mathcal O}$ is compact and
$h_\epsilon$ is continuous, its minimum is attained on the boundary.
The uniform convergence follows from
$\|h_\epsilon-h\|_{L^\infty(\overline{\mathcal O})}
\le\epsilon\sup_{\overline{\mathcal O}}|(x,y)|^2$.
For the second assertion, if either component vanishes identically
then the corresponding equation forces the other to vanish. Otherwise,
given either component $h$, choose a ball $B_r(\xi_0)$ on which $h\ge c>0$.
This choice is possible because $h$ is continuous and is positive at
some point. More precisely, if $h(\xi_0)>0$, take
$c=h(\xi_0)/2$ and then choose $r>0$ so that
$h\ge c$ on $\overline{B_r(\xi_0)}$. The equation for this component
also gives $-\Delta_Hh\ge0$ because the other component is nonnegative.
Fix $L>r$ and define
\[
 \psi(\xi)=c\frac{d(\xi_0,\xi)^{2-Q}-L^{2-Q}}{r^{2-Q}-L^{2-Q}}
 \quad (r<d(\xi_0,\xi)<L).
\]
Because $Q>2$, $s\mapsto s^{2-Q}$ is decreasing, so the denominator
$r^{2-Q}-L^{2-Q}$ is positive and $\psi\ge0$. Left invariance and
$\Delta_H\rho^{2-Q}=0$ away from the origin give
$-\Delta_H\psi=0$ in the annulus. On its inner boundary
$h-\psi\ge c-c=0$, and on its outer boundary $h-\psi=h\ge0$.
Moreover
\[
 -\Delta_H(h-\psi)=(-\Delta_Hh)-(-\Delta_H\psi)\ge0.
\]
The minimum principle therefore gives $h-\psi\ge0$, hence
$h\ge\psi>0$ in the open annulus. For any point outside the inner ball,
choose $L$ larger than its distance from $\xi_0$. That point then lies in
the annulus, which proves positivity everywhere outside the initial ball.
This is also a consequence of Bony's strong minimum principle \cite{Bony}.
\end{proof}

\subsection{Interior regularity}
We record the analytic estimates used below to clarify the dependence of
constants. On fixed concentric balls $B'\Subset B$ we use the interior
estimates and embeddings of Folland \cite{Fol75}. With
$S^{j,l}(B)=\{h: \nabla^i h\in L^l(B),\ 0\le i\le j\}$ and
$\|h\|_{S^{j,l}(B)}=\sum_{i=0}^j\|\nabla^i h\|_{L^l(B)}$, $1<l<\infty$,
they give, for nested balls $B'\Subset B$ and nonnegative integers $j$,
\begin{equation}\label{sest}
 \|h\|_{S^{j+2,l}(B')}\le C\big(\|\Delta h\|_{S^{j,l}(B)}
                                  +\|h\|_{L^l(B)}\big).
\end{equation}
An $S^{j,l}$ bound with $j>i+Q/l$ gives bounded continuous derivatives
through horizontal order $i$ on a smaller ball, with a positive H\"older
exponent if the inequality is strict. Thus an $L^\infty$ bound on $h$ and
$\Delta h$ gives local equicontinuity and a bounded horizontal gradient by
taking $l>Q$. By \cref{minimum}, both components of a nontrivial entire solution are bounded away from zero on each compact ball. The power functions are smooth on these local ranges. Applying \eqref{sest} repeatedly on smaller balls, using the chain rule and the embedding with $l>Q$, yields horizontal derivatives of every order. Since $2T=[D_1,D_{n+1}]$, this also gives smoothness in the central variable. For completeness, fix concentric balls \(B_\rho\Subset B_R\) and a
finite chain \(\rho=\rho_0<\rho_1<\cdots<\rho_N=R\). If \(u,v\) are
bounded on \(B_R\), then \(v^p,u^q\in L^l(B_R)\) for every finite \(l\).
Thus \eqref{sest} with \(j=0\) gives
\(u,v\in S^{2,l}(B_{\rho_{N-1}})\). Choosing \(l>Q\) and using the
subelliptic embedding gives H\"older continuity and bounded horizontal
first derivatives on \(B_{\rho_{N-2}}\). On a compact interval
\([c,C]\subset(0,\infty)\) containing the local ranges of \(u\) and \(v\),
the derivatives of \(t\mapsto t^p\) and \(t\mapsto t^q\) are bounded.
The ordinary chain rule therefore transfers each known horizontal
derivative of \(u,v\) to the corresponding derivative of \(v^p,u^q\).
Applying \eqref{sest} with \(j=1,2,\ldots\) on the nested balls raises
the horizontal order one step at a time. Finally
\[
 [D_i,D_j]f=2\J_{ij}Tf
\]
expresses the central derivative as a linear combination of commutators
of horizontal derivatives. Repeating this identity after differentiation
controls all derivatives containing \(T\), so the solution is smooth on
every smaller ball.
\section{The horizontal Obata identity and its quartic coefficient}\label{sec:obata}
We derive a horizontal counterpart of the Obata estimate in
\cite[Lemma~2.2]{LLW}. We first cancel the central derivative and then determine the coefficient of the quartic term.

\subsection{Cancellation of the central derivative}
For a smooth real function $f$ let
\[
 S_{ij}=\tfrac12(D_iD_j f+D_jD_i f),\quad
 S_0=S-\frac{\Delta f}{m}I_m,\quad s=Tf.
\]
For a symmetric matrix $M$ set
\[
 M^*=\J M\J^{\mathsf T},\quad M^\pm=\tfrac12(M\pm M^*),\quad
 M:N=\sum_{i,j}M_{ij}N_{ij},\quad (\dv M)_j=\sum_iD_iM_{ij}.
\]
Conjugation is a self-adjoint isometric involution. Thus $M^+$ and $M^-$
are orthogonal. The first commutes with $\J$, the second anticommutes
with $\J$, and $\tr M^-=0$.

\begin{lemma}[Horizontal Obata identity]\label{obata}
With $\gamma_0=3/(m+1)$ and $\LL M=M+\gamma_0 M^*$ we have
\begin{align}
 \dv S&=\nabla\Delta f-3\J\nabla s,\qquad
 \dv S^*=(m+1)\J\nabla s,\label{divS}\\
 \dv(\LL S)&=\nabla\Delta f.\label{cancel}
\end{align}
For $\phi\in C_c^\infty(\HH^n)$,
\begin{align}
 \int\phi S_0:\LL S_0
 &=C_m\int\phi(\Delta f)^2+\mathfrak b_f,\qquad
 C_m=\frac{(m-2)(m+2)}{m(m+1)},\label{obint}\\
 \mathfrak b_f
 &=\int\big((\Delta f)\nabla\phi\cdot\nabla f
                -(\LL S)(\nabla\phi,\nabla f)\big).\nonumber
\end{align}
\end{lemma}
\begin{proof}
The decomposition used here follows directly from the commutator:
\[
D_iD_jf-\tfrac12(D_iD_jf+D_jD_if)
  =\tfrac12[D_i,D_j]f=\J_{ij}Tf=\J_{ij}s .
\]
Thus $D_iD_jf=S_{ij}+\J_{ij}s$. Since $T$ commutes with every
$D_i$, the commutator of $D_i^2$ with $D_j$ is
\[
[D_i^2,D_j]
=D_i[D_i,D_j]+[D_i,D_j]D_i
=2\J_{ij}D_iT+2\J_{ij}TD_i
=4\J_{ij}D_iT .
\]
Since $D_iD_j f=S_{ij}+\J_{ij}s$, the commutator rule gives
\[
 [\Delta,D_j]=\sum_i\big(D_i[D_i,D_j]+[D_i,D_j]D_i\big)
             =4\sum_i\J_{ij}D_iT .
\]
Consequently
\[
 \sum_iD_i S_{ij}=D_j\Delta f+(4-1)\sum_i\J_{ij}D_i s
                 =D_j\Delta f-3(\J\nabla s)_j .
\]
To check the sign, $\sum_i\J_{ij}D_i=-(\J\nabla)_j$. Therefore
\[
\begin{aligned}
\sum_iD_iS_{ij}
&=\sum_iD_iD_iD_jf-\sum_i\J_{ij}D_is\\
&=\Delta D_jf-\sum_i\J_{ij}D_is\\
&=D_j\Delta f+4\sum_i\J_{ij}D_is-\sum_i\J_{ij}D_is\\
&=D_j\Delta f-3(\J\nabla s)_j .
\end{aligned}
\]
Skew symmetry gives $\sum_{ik}\J_{ik}D_iD_k
=\tfrac12\sum_{ik}\J_{ik}[D_i,D_k]=mT$. Hence
Indeed,
\[
\sum_{i,k}\J_{ik}D_iD_k
=\frac12\sum_{i,k}\J_{ik}(D_iD_k-D_kD_i)
=\frac12\sum_{i,k}\J_{ik}[D_i,D_k].
\]
Using $[D_i,D_k]=2\J_{ik}T$ and
$\sum_{i,k}\J_{ik}^2=m$ gives
\[
\sum_{i,k}\J_{ik}D_iD_k=\sum_{i,k}\J_{ik}^2T=mT.
\]
\begin{align*}
 \sum_iD_iS^*_{ij}
 &=\sum_{i,k,l}\J_{ik}\J_{jl}D_i(D_kD_l f-\J_{kl}s)\\
 &=m\sum_l\J_{jl}D_l s-\sum_{i,l}(\J^2)_{il}\J_{jl}D_i s
 =(m+1)(\J\nabla s)_j .
\end{align*}
For the first term, apply the preceding contraction to $D_lf$, using
$TD_lf=D_lTf=D_ls$. For the second term, first contract the $k$-index:
\[
\sum_k\J_{ik}\J_{kl}=(\J^2)_{il}=-\delta_{il}.
\]
Consequently
\[
-\sum_{i,k,l}\J_{ik}\J_{jl}\J_{kl}D_is
=-\sum_{i,l}(\J^2)_{il}\J_{jl}D_is
=\sum_i\J_{ji}D_is=(\J\nabla s)_j.
\]
The divergence calculation is now
\[
\dv(\LL S)=\dv S+\gamma_0\dv(S^*)
=\nabla\Delta f+\bigl[-3+\gamma_0(m+1)\bigr]\J\nabla s
=\nabla\Delta f,
\]
because $\gamma_0=3/(m+1)$. Also $\LL S$ is symmetric, whereas
$(\J_{ij}s)_{ij}$ is skew-symmetric, so their Frobenius contraction is
zero. This justifies replacing $D_iD_jf$ by $S_{ij}$ in the next
integral. Integrating by parts twice,
\begin{align*}
 \int\phi S:\LL S
 &=\int\phi\sum_{ij}D_iD_j f\,(\LL S)_{ij}\\
 &=-\int(\LL S)(\nabla\phi,\nabla f)-\int\phi\nabla f\cdot\nabla\Delta f\\
 &=\mathfrak b_f+\int\phi(\Delta f)^2.
\end{align*}
For clarity, the integrations are
\[
\begin{aligned}
 \int\phi D_iD_jf\,(\LL S)_{ij}
 &=-\int D_jf\,D_i\!\left(\phi(\LL S)_{ij}\right)\\
 &=-\int(\LL S)(\nabla\phi,\nabla f)
   -\int\phi\,\nabla f\cdot\dv(\LL S)\\
 &=-\int(\LL S)(\nabla\phi,\nabla f)
   -\int\phi\,\nabla f\cdot\nabla\Delta f .
\end{aligned}
\]
Since $\phi$ is compactly supported, there is no boundary integral. A
second integration by parts gives
\[
-\int\phi\,\nabla f\cdot\nabla\Delta f
=\int\Delta f\,\dv(\phi\nabla f)
=\int\phi(\Delta f)^2+\int(\Delta f)\nabla\phi\cdot\nabla f .
\]
Finally, $\tr S_0=0$ and
$\tr(\LL S)=(1+\gamma_0)\Delta f$, so
\[
S_0:\LL S_0=S:\LL S-\frac{1+\gamma_0}{m}(\Delta f)^2 .
\]
Subtracting $(1+\gamma_0)\int\phi(\Delta f)^2/m$ proves \eqref{obint},
because $1-(1+\gamma_0)/m=C_m$.
\end{proof}

\subsection{The coefficient in the quartic square}
As $m\ge4$, $\gamma_0<1$ and
\[
 M:\LL M=(1+\gamma_0)|M^+|^2+(1-\gamma_0)|M^-|^2,\qquad
 \LL^{-1}M=\frac{M-\gamma_0M^*}{1-\gamma_0^2}.
\]
In horizontal dimension two the coefficient of $|M^-|^2$ and $C_m$
both vanish. This accounts for the restriction $n\ge2$ in this argument.

\begin{proposition}[Quartic estimate]\label{quartic}
For $w>0$ smooth, $\mu>-2$, $P_*>0$ and $\phi\ge0$ smooth and compactly
supported, set
\[
 A_w=w^\mu(\Delta w)^2,\quad B_w=w^{\mu-1}(-\Delta w)|\nabla w|^2,\quad
 G_w=w^{\mu-2}|\nabla w|^4 .
\]
\begin{equation}\label{Pmaxdef}
 P_{\max}:=\frac{Q(Q+2)}{(Q-1)^2}.
\end{equation}
Indeed, since $m=Q-2$,
\[
 \frac{m^2+2}{Q(Q+2)}-\frac1{Q^2}=\frac{m(Q-1)^2}{Q^2(Q+2)},
\]
so the second form of $\mathcal F$ is exactly the first one. Moreover $P_{\max}<Q$ for $Q\ge6$.
There is an explicit boundary term $\mathfrak e$ given in the proof such that
\begin{equation}\label{fourth}
 (\mu+P_*)\int\phi B_w+\mathcal F(\mu,P_*)\int\phi G_w
 \le \int\phi A_w+\mathfrak e ,
\end{equation}
where
\begin{align}
 \mathcal F(\mu,P_*)&=\frac{m-\mu}{Q}P_*-
       \frac{m^2+2}{Q(Q+2)}P_*^2-\frac{\mu^2}4 \nonumber\\
 &=-\left(\frac{\mu}{2}+\frac{P_*}{Q}\right)^2
       +\frac{mP_*}{Q}\left(1-\frac{P_*}{\pmax}\right).\label{coef}
\end{align}
In particular, strict positivity of $\mathcal F$ requires $P_*<\pmax$.
\end{proposition}
\begin{proof}
For $f>0$, let $Y=\nabla f$, $g_f=|Y|^2$ and
$V_f=(Y\otimes Y-g_f I_m/m)/f$. The elementary Frobenius products are
\[
|Y\otimes Y|^2=g_f^2,\qquad (Y\otimes Y):I_m=g_f,\qquad |I_m|^2=m.
\]
Hence
\[
|Y\otimes Y-g_fI_m/m|^2
=g_f^2-\frac2m g_f^2+\frac1m g_f^2
=\frac{m-1}{m}g_f^2.
\]
Since $Y\cdot\J Y=0$, expanding the conjugated product and using
$\J I_m\J^{\mathsf T}=I_m$ gives
\[
V_f:V_f^*=-\frac1m\frac{g_f^2}{f^2}.
\]
Therefore, from $\LL^{-1}M=(M-\gamma_0M^*)/(1-\gamma_0^2)$,
\[
V_f:\LL^{-1}V_f
=\frac{|V_f|^2-\gamma_0(V_f:V_f^*)}{1-\gamma_0^2}
=\frac{m-1+\gamma_0}{m(1-\gamma_0^2)}
  \frac{g_f^2}{f^2}.
\]
\[
 |V_f|^2=\frac{m-1}{m}\frac{g_f^2}{f^2},\qquad
 V_f:V_f^*=-\frac1m\frac{g_f^2}{f^2},\qquad
 V_f:\LL^{-1}V_f=K_m\frac{g_f^2}{f^2},\quad
 K_m=\frac{m-1+\gamma_0}{m(1-\gamma_0^2)}.
\]
Indeed $D_i g_f=2\sum_j(D_jf)(D_iD_jf)$, and the skew part of
$D_iD_jf$ cancels after multiplication by the symmetric factor
$Y_iY_j$. Thus $2S(Y,Y)=\nabla g_f\cdot Y$. Since $V_f$ is trace-free,
$S_0:V_f=S:V_f$, and
\[
2S_0:V_f=\frac{\nabla g_f\cdot Y}{f}
          -\frac{2g_f\Delta f}{mf}.
\]
The product rule gives
\[
\dv\left(\frac{g_fY}{f}\right)
=\frac{\nabla g_f\cdot Y}{f}
 +\frac{g_f\Delta f}{f}-\frac{g_f^2}{f^2}.
\]
Integrating $\dv(\phi g_fY/f)=\nabla\phi\cdot(g_fY/f)
+\phi\dv(g_fY/f)$ and using compact support gives
\[
\int\phi\frac{\nabla g_f\cdot Y}{f}
=\int\phi\left(\frac{g_f^2}{f^2}
 -\frac{g_f\Delta f}{f}\right)
 -\int\frac{g_f}{f}\nabla\phi\cdot Y.
\]
Substitution yields the displayed identity.
\begin{align*}
 2\int\phi S_0:V_f
 &=\int\phi\left(\frac{\nabla g_f\cdot Y}{f}
          -\frac{2g_f\Delta f}{mf}\right)\\
 &=\int\phi\left(\frac{g_f^2}{f^2}
     +\frac{Q}{m}\frac{(-\Delta f)g_f}{f}\right)
       -\int\frac{g_f}{f}\nabla\phi\cdot Y .
\end{align*}
Take $\zeta=(m-2)L_0/(m+1)$ with $L_0>0$.
Before rearranging, expand the nonnegative square as
\[
\begin{aligned}
0&\le\int\phi(S_0-\zeta\LL^{-1}V_f):\LL(S_0-\zeta\LL^{-1}V_f)\\
&=\int\phi S_0:\LL S_0
 -2\zeta\int\phi S_0:V_f
 +\zeta^2\int\phi V_f:\LL^{-1}V_f .
\end{aligned}
\]
Substituting the preceding formula for $2S_0:V_f$, using
\eqref{obint}, and moving the terms containing $g_f$ to the right gives
\begin{align*}
 C_m\int\phi(\Delta f)^2+\mathfrak b_f
 +\zeta\int\frac{g_f}{f}\nabla\phi\cdot Y
 \ \ge\ 
 \frac{\zeta Q}{m}\int\phi\frac{(-\Delta f)g_f}{f}
 +(\zeta-\zeta^2K_m)\int\phi\frac{g_f^2}{f^2}.
\end{align*}
The ratio in this choice is
\[
C_m=\frac{(m-2)(m+2)}{m(m+1)}
    =\frac{(m-2)Q}{m(m+1)},\qquad
\frac{\zeta Q}{mC_m}
=\frac{(m-2)L_0Q/(m+1)}{m(m-2)Q/[m(m+1)]}=L_0.
\]
Also
\[
1-\gamma_0^2=1-\frac9{(m+1)^2}
=\frac{(m-2)(m+4)}{(m+1)^2},
\]
so that
\[
\begin{aligned}
\zeta K_m
&=\frac{(m-2)L_0}{m+1}
\frac{m-1+3/(m+1)}
{m(m-2)(m+4)/(m+1)^2}\\
&=\frac{(m^2+2)L_0}{m(m+4)}.
\end{aligned}
\]

Set $a_0=1+\mu/2$, $f=w^{a_0}$ and $L_0=P_*/a_0$.
The condition $\mu>-2$ is exactly $a_0>0$. The chain rule gives
\[
\nabla f=a_0w^{a_0-1}\nabla w,\qquad
\Delta f=a_0w^{a_0-1}\Delta w+
a_0(a_0-1)w^{a_0-2}|\nabla w|^2,
\]
and therefore
\[
\Delta f=a_0w^{\mu/2}
\left(\Delta w+\frac{\mu}{2w}|\nabla w|^2\right),\qquad
g_f=a_0^2w^\mu|\nabla w|^2.
\]
The boundary term in \eqref{fourth} is
\[
 \mathfrak e=\frac1{a_0^2 C_m}\left(\mathfrak b_f+
                 \zeta\int\frac{g_f}{f}\nabla\phi\cdot Y\right).
\]
Using $\Delta f=a_0 w^{\mu/2}(\Delta w+\mu|\nabla w|^2/(2w))$
and $g_f=a_0^2w^\mu|\nabla w|^2$ gives
\begin{align*}
 a_0^{-2}(\Delta f)^2&=A_w-\mu B_w+\tfrac14\mu^2G_w,\\
 a_0^{-2}L_0(-\Delta f)g_f/f&=P_*B_w-\tfrac12\mu P_*G_w,\\
 a_0^{-2}g_f^2/f^2&=a_0^2G_w .
\end{align*}
The first transformed square follows from
\[
\left(\Delta w+\frac{\mu}{2w}|\nabla w|^2\right)^2
=(\Delta w)^2+\frac{\mu}{w}\Delta w|\nabla w|^2
 +\frac{\mu^2}{4w^2}|\nabla w|^4.
\]
After multiplying by $w^\mu$, the middle term is $-\mu B_w$ because
$B_w=w^{\mu-1}(-\Delta w)|\nabla w|^2$. Likewise
\[
(-\Delta f)\frac{g_f}{f}
=a_0^3\left[-w^{\mu-1}\Delta w|\nabla w|^2
 -\frac{\mu}{2}w^{\mu-2}|\nabla w|^4\right],
\]
and $L_0=P_*/a_0$ removes one factor $a_0$. Thus the coefficient after
division by $a_0^2 C_m$ of $G_w$ on the left
of \eqref{fourth} is therefore
\[
 \frac mQ P_*\left(a_0-\frac{m^2+2}
{m(m+4)}P_*\right)
       -\frac{\mu P_*}{2}-\frac{\mu^2}{4}.
\]
Inserting $a_0$ gives the first line of \eqref{coef}. For the second,
use $(m^2+2)/[Q(Q+2)]-1/Q^2=m(Q-1)^2/[Q^2(Q+2)]$.
\end{proof}

For $0<P_*<\pmax$ the maximizing choice $\mu=-2P_*/Q$ is admissible
since $\pmax<Q$, and the last term in \eqref{coef} is strictly positive.
Thus the threshold is exact for this square.

\subsection{The cutoff error in the quartic estimate}
We give the error bound with an arbitrarily small coefficient. This is
needed because the positive coefficient in \eqref{fourth} depends on the
exponents and can be small. Choose $\chi\in C_c^\infty(B_2)$,
$0\le\chi\le1$, $\chi=1$ on $B_1$, and an integer $K\ge5$. Set
$\phi=\chi^K$. The product rule gives
\begin{align}
 \nabla\phi&=K\chi^{K-1}\nabla\chi,\qquad
 \Delta\phi=K\chi^{K-1}\Delta\chi+K(K-1)\chi^{K-2}|\nabla\chi|^2,\nonumber\\
 |\nabla\phi|&\le C\chi^{K-1},\qquad |\Delta\phi|\le C\chi^{K-2}.\label{cutdiff}
\end{align}
\begin{lemma}\label{cutquartic}
With the notation of \cref{quartic}, for every $\sigma_0>0$,
\begin{equation}\label{cutbound}
 |\mathfrak e|\le \sigma_0\int\phi(A_w+G_w)
       +C_{\sigma_0}\int\chi^{K-4}w^{\mu+2}.
\end{equation}
The constant depends on $m,\mu,P_*,K,\chi,\sigma_0$ and is independent of $w$.
All local integrals in this proof are over $B_2$.
\end{lemma}
\begin{proof}
For the function $f$ in the proof of \cref{quartic}, write
\[
 I_f=\int\phi |S_0|^2,\qquad
 B_f=\int\phi\left((\Delta f)^2+\frac{g_f^2}{f^2}\right),\qquad
 R_f=\int\chi^{K-4}f^2 .
\]
As $|S|\le |S_0|+|\Delta f|/\sqrt m$ and $|\LL S|\le(1+\gamma_0)|S|$,
the two terms of $\mathfrak b_f$ in \eqref{obint} satisfy
\[
 |\mathfrak b_f|
 \le C\int\chi^{K-1}(|S_0|+|\Delta f|)\sqrt{g_f}.
\]
Here we used $|\nabla\phi|\le C\chi^{K-1}$ and
$|\nabla f|=\sqrt{g_f}$. The factor $|S_0|$ is measured by $I_f$,
whereas $|\Delta f|$ is measured by $B_f$, so
\[
\int\chi^K(|S_0|+|\Delta f|)^2
\le 2I_f+2\int\phi(\Delta f)^2\le 2(I_f+B_f).
\]
We use the factorization
\begin{align*}
 \chi^{K-1}(|S_0|+|\Delta f|)\sqrt{g_f}
 &=\big[\chi^K(|S_0|+|\Delta f|)^2\big]^{1/2}
   \big[\chi^K g_f^2/f^2\big]^{1/4}\big[\chi^{K-4}f^2\big]^{1/4}.
\end{align*}
The powers of $\chi$ sum to $K/2+K/4+(K-4)/4=K-1$.
H\"older with exponents $2,4,4$ gives
$|\mathfrak b_f|\le C(I_f+B_f)^{1/2}B_f^{1/4}R_f^{1/4}$.
Explicitly, the three factors are in $L^2,L^4,L^4$, and
$1/2+1/4+1/4=1$, so their product is integrable. Since
$I_f+B_f\ge B_f$, this is bounded by
$C(I_f+B_f)^{3/4}R_f^{1/4}$.
For the other boundary term the factorization is
\[
 \chi^{K-1}g_f^{3/2}/f
 =[\chi^K g_f^2/f^2]^{3/4}[\chi^{K-4}f^2]^{1/4}.
\]
It follows that for each $\theta>0$,
\begin{align}
 |\mathfrak b_f|+
 \left|\int (g_f/f)\nabla\phi\cdot\nabla f\right|
 &\le C(I_f+B_f)^{3/4}R_f^{1/4}
\le\theta(I_f+B_f)+C_\theta R_f .\label{rawcut}
\end{align}
To verify the last inequality, use Young's inequality
$ab\le3a^{4/3}/4+b^4/4$ with
$a=(4\theta/3)^{3/4}(I_f+B_f)^{3/4}$ and
$b=C(4\theta/3)^{-3/4}R_f^{1/4}$.

By the eigenvalue decomposition of $\LL$,
$M:\LL M\ge(1-\gamma_0)|M|^2$ for symmetric $M$. Hence
$\int\phi S_0:\LL S_0\ge(1-\gamma_0)I_f$. Combining this with
\eqref{obint} and positivity of $\LL$ gives
$(1-\gamma_0)I_f\le C_m B_f+|\mathfrak b_f|$.
Choosing $\theta=(1-\gamma_0)/2$ in \eqref{rawcut} first gives
\[
 \frac{1-\gamma_0}2 I_f\le
 \left(C_m+\frac{1-\gamma_0}2\right)B_f+C R_f,
 \qquad I_f\le C'(B_f+R_f).
\]
Inserting this fixed bound back into \eqref{rawcut} with a new, arbitrary
$\theta$ makes the coefficient of $B_f$ as small as required.
Finally, for $f=w^{a_0}$ and $a_0=1+\mu/2$,
\begin{align*}
 (\Delta f)^2
 &\le 2a_0^2w^\mu(\Delta w)^2
       +\tfrac12a_0^2\mu^2 w^{\mu-2}|\nabla w|^4,\\
 g_f^2/f^2&=a_0^4G_w,\qquad f^2=w^{\mu+2}.
\end{align*}
Thus $B_f\le C\int\phi(A_w+G_w)$. Including the fixed prefactors
$1/(a_0^2C_m)$ and $\zeta$ in the formula for $\mathfrak e$ and choosing
$\theta$ small enough gives \eqref{cutbound}.
\end{proof}

\section{Balanced weights and control of the lower powers}\label{sec:mass}
\subsection{Matching the two scaling degrees}
Throughout \cref{sec:mass,sec:pic,sec:par} we take $p\ge q\ge1$,
$pq>1$ and $S_{p,q}>(Q-2)/Q$. Use the notation
\begin{equation}\label{Tscale}
 \tsc=\alpha+\beta+2,\quad h_0=\tsc-3,\quad
 r+2=\frac{h_0}{\alpha},\quad s+2=\frac{h_0}{\beta},\quad
 a_0=\frac3{\tsc},\quad L_0=1+a_0 .
\end{equation}
Here and until the end of \cref{sec:par}, $a_0,L_0$ are the weights
in \eqref{Tscale}, independent of the auxiliary variables in the proof
of \cref{quartic}. The symbol $\tsc$ is a number, distinct from the
central derivative $T$. From \eqref{ab},
\begin{align}
 \tsc
 &=\frac{2(p+1)+2(q+1)+2(pq-1)}{pq-1}
 =\frac{2(p+1)(q+1)}{pq-1}
 =\frac{2}{1-S_{p,q}}\nonumber\\
 &=\alpha(q+1)=\beta(p+1)>Q .\label{Tformula}
\end{align}
The last inequality follows from $0<1-S_{p,q}<2/Q$.
Dividing the two weight relations by \eqref{Tformula} yields
\begin{align}
 \frac{r+2}{q+1}=\frac{s+2}{p+1}=1-a_0,\qquad
 r+1=q-a_0(q+1),\quad s+1=p-a_0(p+1).\label{rs}
\end{align}
We first give the argument under the assumptions
\begin{equation}\label{rsreq}
 -1<r\le0,\qquad s>-1 .
\end{equation}
They will follow from \eqref{critO} in \cref{sec:par}.

Let $u,v$ be any smooth positive solution in $B_2$, with no prescribed
boundary values. Choose $K>2\tsc$ an integer and $\chi,\phi=\chi^K$ as
in \eqref{cutdiff}. Define
\begin{align}
 A&=u^rv^{2p},& B&=v^su^{2q},&
 G_u&=u^{r-2}|\nabla u|^4,& G_v&=v^{s-2}|\nabla v|^4,\label{AG}\\
 U&=u^{q+1},& V&=v^{p+1},&
 \en&=\int_{B_2}\phi(A+B+G_u+G_v).\nonumber
\end{align}
These uses of $U,V$ are confined to the proof of \cref{thmO}.
The choice of the number three in $h_0$ gives both a positive gain of
one in the scaling degree and lower powers in the cutoff estimates.
Indeed,
\begin{align*}
 \alpha r+2p\beta&=\alpha(r+2)+4=h_0+4=\tsc+1,\\
 \beta s+2q\alpha&=\beta(s+2)+4=h_0+4=\tsc+1,\\
 \alpha(r-2)+4(\alpha+1)&=\alpha(r+2)+4=\tsc+1,\\
 \beta(s-2)+4(\beta+1)&=\beta(s+2)+4=\tsc+1 .
\end{align*}
Below, all integrals without a domain are over $B_2$ and constants
may depend on $m,p,q,K,\chi$ and fixed auxiliary parameters, never on
the positive solution in that ball.

\subsection{A cutoff form of H\"older's inequality}
\begin{lemma}\label{weightedH}
Suppose $f_i\ge0$ and $\theta_i>0$ for $1\le i\le l$,
$\theta=\sum_i\theta_i<1$, $j\ge0$ and $K(1-\theta)\ge j$. Then
\begin{equation}\label{wh}
 \int\chi^{K-j}\prod_{i=1}^l f_i^{\theta_i}
 \le |B_2|^{1-\theta}\prod_{i=1}^l
                       \left(\int\phi f_i\right)^{\theta_i}.
\end{equation}
\end{lemma}
\begin{proof}
Since $\phi=\chi^K$,
\[
\chi^{K-j}\prod_i f_i^{\theta_i}
=\chi^{K(1-\theta)-j}\prod_i(\phi f_i)^{\theta_i}.
\]
The exponent $K(1-\theta)-j$ is nonnegative by assumption, and
$0\le\chi\le1$, so the first factor is bounded by one. Put
$r_i=1/\theta_i$ and $r_0=1/(1-\theta)$. Then
\[
\sum_{i=1}^l\frac1{r_i}+\frac1{r_0}
=\sum_i\theta_i+(1-\theta)=1.
\]
H\"older applied to the $l+1$ factors
$\{(\phi f_i)^{\theta_i}\}_{i=1}^l$ and the constant function one gives
\[
\int_{B_2}\prod_i(\phi f_i)^{\theta_i}
\le\prod_i\left(\int_{B_2}\phi f_i\right)^{\theta_i}
 |B_2|^{1-\theta},
\]
which is \eqref{wh}.
\end{proof}

\begin{lemma}[Lower powers]\label{lowermass}
For every $\sigma_0>0$ there is a constant $C_{\sigma_0}$ such that
\begin{equation}\label{lowbound}
 \int\phi(U+V)\le\sigma_0\en+C_{\sigma_0}.
\end{equation}
\end{lemma}
\begin{proof}
\step{Pointwise control of one reaction}
On the set $U\ge V$, taking the positive $1/(q+1)$ power gives
$u\ge v^{(p+1)/(q+1)}$. Raising to $2q$ and multiplying by $v^s$ gives
$B=v^su^{2q}\ge v^{s+2q(p+1)/(q+1)}$. The exponent divided by $p+1$ equals
\[
 \frac{s}{p+1}+\frac{2q}{q+1}
 =1-\frac3{\tsc}
-\frac2{p+1}+2-\frac2{q+1}
=3-\frac3{\tsc}-2S_{p,q}=1+\frac1{\tsc}.
\]
Thus $B\ge V^{1+1/\tsc}$ on this set. On $U\le V$,
$u\le v^{(p+1)/(q+1)}$. Since $r\le0$, raising to the power $r$
reverses the inequality, and hence
$A=u^rv^{2p}\ge v^{2p+r(p+1)/(q+1)}$. The exponent divided by $p+1$ is
\[
 \frac{2p}{p+1}+\frac r{q+1}
=2-\frac2{p+1}+1-\frac3{\tsc}-\frac2{q+1}=1+\frac1{\tsc}.
\]
Thus $A\ge V^{1+1/\tsc}$ on this set. Combining the two regions gives
$V^{1+1/\tsc}\le A+B$, and therefore
$V\le(A+B)^{\tsc/(\tsc+1)}$ everywhere. Applying \eqref{wh}
with $j=0$ gives
\begin{equation}\label{vlow}
 V_0:=\int\phi V\le C\left(\int\phi(A+B)\right)^{\tsc/(\tsc+1)}
                         \le C\en^{\tsc/(\tsc+1)}.
\end{equation}

\step{Cross-testing}
Test $-\Delta v=u^q$ by $\phi u$ and $-\Delta u=v^p$ by $\phi v$.
The first identity comes from
$\int\phi u^{q+1}=\int\nabla v\cdot\nabla(\phi u)$, and the
second from $\int\phi v^{p+1}=\int\nabla u\cdot\nabla(\phi v)$.
Thus, with $U_0=\int\phi U$, we get
\begin{align*}
 U_0&=\int\phi\nabla u\cdot\nabla v+\int u\nabla v\cdot\nabla\phi,\\
 V_0&=\int\phi\nabla u\cdot\nabla v+\int v\nabla u\cdot\nabla\phi.
\end{align*}
Subtracting gives
$U_0-V_0=\int(u\nabla v-v\nabla u)\cdot\nabla\phi$. Since
$u\nabla v=\nabla(uv)-v\nabla u$,
\[
U_0-V_0=\int\nabla(uv)\cdot\nabla\phi
-2\int v\nabla u\cdot\nabla\phi.
\]
The first term equals $-\int uv\Delta\phi$ by one more horizontal
integration by parts, which gives
\begin{equation}\label{crosslow}
 U_0=V_0-\int uv\Delta\phi-2\int v\nabla u\cdot\nabla\phi .
\end{equation}
For the first error, $uv=U^{1/(q+1)}V^{1/(p+1)}$ and its exponent sum is
$S_{p,q}=1-2/\tsc$. Thus $K(1-S_{p,q})=2K/\tsc>2$.
By \eqref{cutdiff} and \eqref{wh} with $j=2$,
\[
 \left|\int uv\Delta\phi\right|
 \le C U_0^{1/(q+1)} V_0^{1/(p+1)}
 \le C(U_0+V_0)^{1-2/\tsc}.
\]
For the second use
\[
 v|\nabla u|=G_u^{1/4}U^{(2-r)/(4(q+1))}V^{1/(p+1)} .
\]
This is an exact factorization because
$G_u^{1/4}=u^{(r-2)/4}|\nabla u|$ and the remaining power of $u$ is
$u^{(2-r)/4}=U^{(2-r)/(4(q+1))}$.
The identity $2-r=4-(r+2)$ and \eqref{rs} give the sum of powers
\[
 \frac14+\frac{2-r}{4(q+1)}+\frac1{p+1}
 =\frac14+S_{p,q}-\frac14\left(1-\frac3\tsc\right)
 =1-\frac5{4\tsc}.
\]
Since $5K/(4\tsc)>1$, applying \eqref{wh} with $j=1$ yields
\begin{align*}
 \left|\int v\nabla u\cdot\nabla\phi\right|
 &\le C\left(\int\phi G_u\right)^{1/4}
                U_0^{(2-r)/(4(q+1))} V_0^{1/(p+1)}
 \le C(\en+U_0+V_0)^{1-5/(4\tsc)} .
\end{align*}

\step{Absorption}
Let $H_0=U_0+V_0$. Combining \eqref{vlow} and \eqref{crosslow} gives
\[
 H_0\le C\en^{\tsc/(\tsc+1)}+C H_0^{1-2/\tsc}
                     +C(\en+H_0)^{1-5/(4\tsc)} .
\]
Because $\tsc>Q\ge6$, all exponents on the right are strictly between
zero and one. Concavity also gives
$(\en+H_0)^\theta\le\en^\theta+H_0^\theta$ for $0<\theta<1$.
For $x\ge0$, $0<\theta<1$, $C>0$ and $\rho_0>0$, the maximum of
$Cx^\theta-\rho_0 x$ occurs at
$x=(C\theta/\rho_0)^{1/(1-\theta)}$. Substitution gives
\[
 Cx^\theta\le\rho_0x+
 (1-\theta)C(C\theta/\rho_0)^{\theta/(1-\theta)}.
\]
Use this inequality on every sublinear term. Applying it to the
$H_0$-terms and to the $\en$-terms and collecting the resulting linear
terms gives
$(1-2\rho_0)H_0\le2\rho_0\en+C_{\rho_0}$. Taking
$0<\rho_0\le\min\{1/4,\sigma_0/4\}$ proves \eqref{lowbound}.
\end{proof}

\subsection{The order of the error limits}
If $\en$ had no uniform bound, there would exist a sequence of such
solutions with $\en\to\infty$. Suppress the sequence index. In the
remainder of this local argument $o(\en)$ means a quantity whose absolute
value divided by $\en$ tends to zero along the sequence.
For every fixed $\sigma_0>0$ divide \eqref{lowbound} by $\en$, take
the upper limit, and then let $\sigma_0\downarrow0$. This gives
$U_0+V_0=o(\en)$. Using \eqref{rs}, \eqref{wh} and $K>2\tsc$ yields
\begin{align}
 \int\chi^{K-4}(u^{r+2}+v^{s+2})
 &\le C\left(U_0^{1-3/\tsc}+V_0^{1-3/\tsc}\right)=o(\en),\label{low4}\\
 \int\chi^{K-2}(U^{1-1/\tsc}+V^{1-1/\tsc})
 &\le C\left(U_0^{1-1/\tsc}+V_0^{1-1/\tsc}\right)=o(\en).\label{low2}
\end{align}
Here $u^{r+2}=U^{(r+2)/(q+1)}=U^{1-3/\tsc}$ and
$v^{s+2}=V^{1-3/\tsc}$ by \eqref{rs}. In the first application of
\eqref{wh}, the unused cutoff exponent is
$K(3/\tsc)-4>0$, because $K>2\tsc$. Similarly,
$U^{1-1/\tsc}$ and $V^{1-1/\tsc}$ leave the exponent
$K/\tsc-2>0$ in the second line. If $U_0/\en\to0$ and
$0<\theta<1$, then
\[
\frac{U_0^\theta}{\en}
=\left(\frac{U_0}{\en}\right)^\theta\en^{\theta-1}\longrightarrow0,
\]
and the same holds for $V_0$. This proves the two little-$o$ claims.
In particular, \eqref{cutbound} for
$(w,\mu)=(u,r)$ and $(v,s)$ gives
\[
 \limsup_{\en\to\infty}\frac{|\mathfrak e_u|+|\mathfrak e_v|}{\en}
 \le\sigma_0
\]
for every fixed $\sigma_0>0$ by \eqref{low4}. Thus both errors are
$o(\en)$. There is no need for uniformity of $C_{\sigma_0}$ as
$\sigma_0$ tends to zero.

\section{Two Picone inequalities and the local bound}\label{sec:pic}
\subsection{The weights for interpolation}
We continue under \eqref{rsreq} and the temporary assumption
$\en\to\infty$. Define
\[
 \gz=\frac{u^{q+1}}{v^{p+1}},\qquad \wf=u^{r+1}v^p,\qquad
 X_u=\nabla\log u,\qquad X_v=\nabla\log v .
\]
For every real $j$ set
\begin{align}
 M_j&=\int\phi A\gz^j,&
 \mathcal X_j&=\int\phi\wf\gz^j|X_u|^2,\nonumber\\
 \mathcal Y_j&=\int\phi\wf\gz^j|X_v|^2,&
 \mathcal D_j&=\int\phi\wf\gz^j X_u\cdot X_v .\label{momdef}
\end{align}
All powers are well defined on the compact support because each solution
is positive. For clarity the unintegrated weights are
\[
 \wf\gz^j=u^{r+1+j(q+1)}v^{p-j(p+1)},\qquad
 A\gz^j=u^{r+j(q+1)}v^{2p-j(p+1)} .
\]
Since $a_0(q+1)=q-r-1$ and $a_0(p+1)=p-s-1$, these identities give
\begin{align}
 \wf\gz^{a_0}&=u^
{r+1+q-r-1}v^{p-(p-s-1)}=u^q v^{s+1},\nonumber\\
 A\gz^{L_0}&=u^{r+q+1+q-r-1}v^{2p-(p+1)-(p-s-1)}
             =u^{2q}v^s=B .\label{ends}
\end{align}
In particular $M_0=\int\phi A$ and $M_{L_0}=\int\phi B$.

Let $P_1,P_2>0$ satisfy
\begin{equation}\label{posreq}
 \mathcal F(r,P_1)>0,\quad \mathcal F(s,P_2)>0,\quad
 P_1+2r>0,\quad P_2+2s>0.
\end{equation}
Write $\mu_1=r+P_1$, $\mu_2=s+P_2$. Each is positive because it is
the mean of $P_i$ and $P_i+2r$ or $P_i+2s$, respectively.
In \eqref{fourth} for $u$ the mixed density is
$u^{r-1}v^p|\nabla u|^2=\wf |X_u|^2$ and for $v$ it is
$v^{s-1}u^q|\nabla v|^2=\wf\gz^{a_0}|X_v|^2$.
Consequently, by the error estimates of \cref{sec:mass},
\begin{align}
 \mu_1\mathcal X_0+\mathcal F(r,P_1)\int\phi G_u&\le M_0+o(\en),\label{xupper}\\
 \mu_2\mathcal Y_{a_0}+\mathcal F(s,P_2)\int\phi G_v&\le M_{L_0}+o(\en).
 \label{yupper}
\end{align}

\begin{lemma}[Lower bounds in the opposite directions]\label{picone}
Under \eqref{posreq},
\begin{equation}\label{lowerpic}
 \mathcal Y_0\ge\frac{P_1^2}{p^2\mu_1}M_0+o(\en),\qquad
 \mathcal X_{a_0}\ge\frac{P_2^2}{q^2\mu_2}M_{L_0}+o(\en).
\end{equation}
\end{lemma}
\begin{proof}
Testing $-\Delta u=v^p$ by $\phi u^r v^p$ gives
\begin{align*}
 M_0&=r\int\phi u^{r-1}v^p|\nabla u|^2+
 p\int\phi u^r v^{p-1}\nabla u\cdot\nabla v
       +\int u^r v^p\nabla u\cdot\nabla\phi\\
 &=r\mathcal X_0+p\mathcal D_0+E_1 .
\end{align*}
Here the left side is $M_0=\int\phi u^rv^{2p}$, and horizontal
integration by parts expands the test as
\[
\begin{aligned}
\int\nabla u\cdot\nabla(\phi u^rv^p)
={}&r\int\phi u^{r-1}v^p|\nabla u|^2
+p\int\phi u^rv^{p-1}\nabla u\cdot\nabla v\\
&+\int u^rv^p\nabla u\cdot\nabla\phi .
\end{aligned}
\]
Testing $-\Delta v=u^q$ by $\phi v^s u^q$ gives
\begin{align*}
 M_{L_0}&=s\int\phi v^{s-1}u^q|\nabla v|^2+
 q\int\phi v^s u^{q-1}\nabla u\cdot\nabla v
       +\int v^s u^q\nabla v\cdot\nabla\phi\\
 &=s\mathcal Y_{a_0}+q\mathcal D_{a_0}+E_2.
\end{align*}
The factorizations
\[
 u^r v^p|\nabla u|=A^{1/2}G_u^{1/4}(u^{r+2})^{1/4},\qquad
 v^s u^q|\nabla v|=B^{1/2}G_v^{1/4}(v^{s+2})^{1/4}
\]
follow because $r/2+(r-2)/4+(r+2)/4=r$ and
$s/2+(s-2)/4+(s+2)/4=s$. Apply \eqref{cutdiff} and H\"older with
$2,4,4$, using $K/2+K/4+(K-4)/4=K-1$, to get
\begin{align*}
 |E_1|&\le C M_0^{1/2}\left(\int\phi G_u\right)^{1/4}
                   \left(\int\chi^{K-4}u^{r+2}\right)^{1/4}=o(\en),\\
 |E_2|&\le C M_{L_0}^{1/2}\left(\int\phi G_v\right)^{1/4}
                   \left(\int\chi^{K-4}v^{s+2}\right)^{1/4}=o(\en).
\end{align*}
Each of the first two integrals is at most $\en$, and the last one is
$o(\en)$ by \eqref{low4}. The factorization behind these estimates is
For the first error, it is explicitly
\[
u^rv^p|\nabla u|
=\bigl(u^{2r}v^{2p}\bigr)^{1/2}
\bigl(u^{r-2}|\nabla u|^4\bigr)^{1/4}
\bigl(u^{r+2}\bigr)^{1/4}.
\]
The powers of $\chi$ contributed by $|\nabla\phi|$ and the three
Holder factors are $K-1=K/2+K/4+(K-4)/4$. Hence Holder with
exponents $2,4,4$ gives the displayed bound. After division by $\en$,
the first error is bounded by
$C\en^{-1/2}\en^{1/4}o(\en)^{1/4}=o(1)$, and the second is identical.
\[
 \mathcal D_0=\frac{M_0-r\mathcal X_0}{p}+o(\en),\qquad
 \mathcal D_{a_0}=\frac{M_{L_0}-s\mathcal Y_{a_0}}q+o(\en).
\]
The first Picone square is
\[
 0\le\int\phi\wf\left|X_v-\frac{P_1}{p}X_u\right|^2
 =\mathcal Y_0-\frac{2P_1}p\mathcal D_0+\frac{P_1^2}{p^2}\mathcal X_0 .
\]
This is just the pointwise identity
$|X_v-(P_1/p)X_u|^2=|X_v|^2
-2(P_1/p)X_u\cdot X_v+(P_1^2/p^2)|X_u|^2$, multiplied by
the nonnegative weight $\phi\wf$ and integrated.
Using the formula for $\mathcal D_0$ and then \eqref{xupper} with the
negative coefficient of $\mathcal X_0$ gives
\begin{align*}
 \mathcal Y_0
 &\ge\frac{2P_1}{p^2}M_0-\frac{P_1(P_1+2r)}{p^2}\mathcal X_0+o(\en)\\
 &\ge\frac{2P_1\mu_1-P_1(P_1+2r)}{p^2\mu_1}M_0+o(\en)
   =\frac{P_1^2}{p^2\mu_1}M_0+o(\en).
\end{align*}
Because $P_1+2r>0$, the coefficient of $\mathcal X_0$ in the first
line is negative. The estimate \eqref{xupper} implies
$\mathcal X_0\le(M_0+o(\en))/\mu_1$ after discarding its nonnegative
quartic term. Substitution gives
\[
\frac{2P_1}{p^2}M_0
-\frac{P_1(P_1+2r)}{p^2\mu_1}M_0
=\frac{P_1[2\mu_1-(P_1+2r)]}{p^2\mu_1}M_0
=\frac{P_1^2}{p^2\mu_1}M_0.
\]
For the other direction expand
\[
 0\le\int\phi\wf\gz^{a_0}\left|X_u-\frac{P_2}q X_v\right|^2
 =\mathcal X_{a_0}-\frac{2P_2}q\mathcal D_{a_0}
                +\frac{P_2^2}{q^2}\mathcal Y_{a_0}.
\]
Insert the expression for $\mathcal D_{a_0}$ and use \eqref{yupper}.
Since $P_2+2s>0$,
\begin{align*}
 \mathcal X_{a_0}
 &\ge\frac{2P_2}{q^2}M_{L_0}
             -\frac{P_2(P_2+2s)}{q^2}\mathcal Y_{a_0}+o(\en)\\
 &\ge\frac{2P_2\mu_2-P_2(P_2+2s)}{q^2\mu_2}M_{L_0}+o(\en)
 =\frac{P_2^2}{q^2\mu_2}M_{L_0}+o(\en).
\end{align*}
Only $p,q$ and the positive numbers $\mu_1,\mu_2$ have been used as
divisors. The test remains valid when $q=1$.
\end{proof}

\subsection{Two pure-power tests}
Set
\begin{equation}\label{endpointindices}
 b_0=\frac p{p+1},\quad l_0=-\frac{r+1}{q+1},\qquad
 J_1=r+(q+1)b_0,\quad J_2=p-1-(p+1)l_0 .
\end{equation}
Then $p-(p+1)b_0=0$ and $r+1+(q+1)l_0=0$, so
\begin{align*}
 \wf\gz^{b_0}=u^{J_1+1},\qquad &A\gz^{b_0}=u^{J_1}v^p,\\
 \wf\gz^{l_0}=v^{J_2+1},\qquad &A\gz^{1+l_0}=u^qv^{J_2}.
\end{align*}
For example,
\[
\wf\gz^{b_0}
=u^{r+1+b_0(q+1)}v^{p-b_0(p+1)}
=u^{J_1+1},
\]
because the exponent of $v$ is zero. The identity
$A\gz^{b_0}=u^{J_1}v^p$ is obtained in the same way, and the two
identities with $l_0$ follow from $r+1+(q+1)l_0=0$.
The exponents can also be read from \eqref{Tformula}:
\begin{align*}
 \alpha J_1
 &=\tsc-3-2\alpha+\tsc\,p/(p+1)
 =\tsc-3-2\alpha+p\beta=\beta+1,\\
 \beta J_2
 &=\beta(p-1)+\frac{\beta(p+1)}{q+1}(r+1)\\
 &=\alpha+2-\beta+\alpha(r+1)
 =\alpha+2-\beta+\tsc-3-\alpha=\alpha+1 .
\end{align*}
In particular $J_1,J_2>0$ and $\alpha(J_1+1)=\beta(J_2+1)=\tsc-1$.
Thus $u^{J_1+1}=U^{1-1/\tsc}$ and $v^{J_2+1}=V^{1-1/\tsc}$.

\begin{lemma}\label{purelem}
The two further gradient moments satisfy
\begin{equation}\label{pure}
 J_1\mathcal X_{b_0}=M_{b_0}+o(\en),\qquad
 J_2\mathcal Y_{l_0}=M_{1+l_0}+o(\en).
\end{equation}
\end{lemma}
\begin{proof}
Using the test functions $\phi u^{J_1}$ and $\phi v^{J_2}$ in the first
and second equations, respectively, gives
\begin{align*}
 M_{b_0}
 &=J_1\int\phi u^{J_1-1}|\nabla u|^2+
    \frac1{J_1+1}\int\nabla(u^{J_1+1})\cdot\nabla\phi\\
 &=J_1\mathcal X_{b_0}-\frac1{J_1+1}\int u^{J_1+1}\Delta\phi,\\
 M_{1+l_0}
 &=J_2\int\phi v^{J_2-1}|\nabla v|^2+
    \frac1{J_2+1}\int\nabla(v^{J_2+1})\cdot\nabla\phi\\
 &=J_2\mathcal Y_{l_0}-\frac1{J_2+1}\int v^{J_2+1}\Delta\phi.
\end{align*}
For the first test,
\[
\int\nabla u\cdot\nabla(\phi u^{J_1})
=J_1\int\phi u^{J_1-1}|\nabla u|^2
+\int u^{J_1}\nabla u\cdot\nabla\phi .
\]
Since $\nabla(u^{J_1+1})=(J_1+1)u^{J_1}\nabla u$, the last
term is $-(J_1+1)^{-1}\int u^{J_1+1}\Delta\phi$ after one more
integration by parts. The second equation is identical with $u,J_1$
replaced by $v,J_2$. Finally,
$|\Delta\phi|\le C\chi^{K-2}$ and
$u^{J_1+1}=U^{1-1/\tsc}$,
$v^{J_2+1}=V^{1-1/\tsc}$, so \eqref{low2} makes both cutoff terms
$o(\en)$.
The absolute values of the last terms sum to at most
$C\int\chi^{K-2}(U^{1-1/\tsc}+V^{1-1/\tsc})=o(\en)$ by
\eqref{cutdiff} and \eqref{low2}. Moving these two terms to the other
side proves \eqref{pure}.
\end{proof}

\subsection{Eliminating the relative sizes of the two source integrals}
Define
\begin{equation}\label{thetas}
 \dtp=\frac{s+1}{p}=1-\frac{a_0(p+1)}p,\qquad
 \dtn=\frac{r+1}{q}=1-\frac{a_0(q+1)}q .
\end{equation}
By \eqref{rsreq} and $a_0>0$, $0<\dtp,\dtn<1$.
Using $l_0=-q\dtn/(q+1)$ gives
\[
 (1-\dtp)b_0=a_0,\qquad
 \dtn a_0+(1-\dtn)l_0=\dtn a_0-\frac{a_0(q+1)}q\frac{q\dtn}{q+1}=0 .
\]
Moreover $0<b_0<1<L_0$ and
$1+l_0=1-q/(q+1)+a_0=1/(q+1)+a_0\in(0,L_0)$.

\begin{proposition}[Sufficient algebraic criterion]\label{suff}
Suppose \eqref{rsreq} and \eqref{posreq} hold. Put
\[
 K_1=\dtp+(1-\dtp)\frac{\mu_1}{J_1},\qquad
 K_2=\dtn+(1-\dtn)\frac{\mu_2}{J_2}.
\]
If
\begin{equation}\label{jointcriterion}
 P_1^2P_2^2>p^2q^2 K_1 K_2 ,
\end{equation}
then $\en$ is uniformly bounded for all positive solutions on $B_2$,
and \eqref{sys} admits no nonzero nonnegative entire solution.
\end{proposition}
\begin{proof}
For $0<\theta<1$ and any nonnegative weight $F_*$, use the factorization
\[
 F_*\gz^{\theta i+(1-\theta)j}
   =(F_*\gz^i)^\theta(F_*\gz^j)^{1-\theta}.
\]
Integration and H\"older with exponents $1/\theta,1/(1-\theta)$ show
that the corresponding moments are logarithmically convex. Taking
$F_*=\phi\wf|X_u|^2$, $\phi\wf|X_v|^2$ and $\phi A$, respectively, gives
For example, since $a_0=\dtp\cdot0+(1-\dtp)b_0$,
\[
\phi\wf\gz^{a_0}|X_u|^2
=(\phi\wf|X_u|^2)^{\dtp}
 (\phi\wf\gz^{b_0}|X_u|^2)^{1-\dtp}.
\]
Holder with exponents $1/\dtp$ and $1/(1-\dtp)$ gives the first
inequality in \eqref{interp}. The second follows from
$0=\dtn a_0+(1-\dtn)l_0$, and the same argument with $X_v$.
For $M_j$, use
$j=(1-j/L_0)0+(j/L_0)L_0$ in the factorization and apply the same
two-factor Holder inequality.
\begin{align}
 \mathcal X_{a_0}&\le\mathcal X_0^{\dtp}\mathcal X_{b_0}^{1-\dtp},
 &\mathcal Y_0&\le\mathcal Y_{a_0}^{\dtn}\mathcal Y_{l_0}^{1-\dtn},
 \label{interp}\\
 M_j&\le M_0^{1-j/L_0}M_{L_0}^{
j/L_0}
 &&(0<j<L_0).\label{mconv}
\end{align}

Assume that the sequence with $\en\to\infty$ exists. As
$0\le M_0,M_{L_0}\le\en$, pass to a subsequence such that
\[
 \frac{M_0}{\en}\to A_0,\qquad \frac{M_{L_0}}{\en}\to B_0 .
\]
If both limits vanished, division of \eqref{xupper} and \eqref{yupper}
by $\en$, followed by the positivity in \eqref{posreq}, would give
$\int\phi G_u/\en\to0$ and $\int\phi G_v/\en\to0$. This contradicts
$1=(M_0+M_{L_0}+\int\phi G_u+\int\phi G_v)/\en$. Hence $A_0+B_0>0$.

From \eqref{xupper}, \eqref{yupper}, \eqref{pure} and \eqref{mconv}
the four upper bounds are
\begin{align*}
 \limsup\frac{\mathcal X_0}{\en}&\le\frac{A_0}{\mu_1},&
 \limsup\frac{\mathcal X_{b_0}}{\en}
   &\le\frac{A_0^{1-b_0/L_0}B_0^{b_0/L_0}}{J_1},\\
 \limsup\frac{\mathcal Y_{a_0}}{\en}&\le\frac{B_0}{\mu_2},&
 \limsup\frac{\mathcal Y_{l_0}}{\en}
   &\le\frac{A_0^{1-(1+l_0)/L_0}B_0^{(1+l_0)/L_0}}{J_2}.
\end{align*}
All four normalized quantities are nonnegative and bounded. Applying
\eqref{lowerpic} and the first estimate of \eqref{interp}, we obtain
\begin{align}
 \frac{P_2^2 B_0}{q^2\mu_2}
 &\le\liminf\frac{\mathcal X_{a_0}}{\en}
 \le\limsup\frac{\mathcal X_{a_0}}{\en}\nonumber\\
 &\le\left(\frac{A_0}{\mu_1}\right)^{\dtp}
 \left(\frac{A_0^{1-b_0/L_0}B_0^{b_0/L_0}}{J_1}\right)^{1-\dtp}
 =\mu_1^{-\dtp}J_1^{\dtp-1}A_0^{1/L_0}B_0^{a_0/L_0}.\label{limx}
\end{align}
The exponent of $A_0$ in the last product is
\[
\dtp+(1-\dtp)\left(1-\frac{b_0}{L_0}\right)
=1-\frac{(1-\dtp)b_0}{L_0}
=1-\frac{a_0}{L_0}=\frac1{L_0},
\]
while the exponent of $B_0$ is
$(1-\dtp)b_0/L_0=a_0/L_0$. Using the other direction in \eqref{lowerpic}
and the second estimate of \eqref{interp} gives
\begin{align}
 \frac{P_1^2 A_0}{p^2\mu_1}
 &\le\liminf\frac{\mathcal Y_0}{\en}
 \le\limsup\frac{\mathcal Y_0}{\en}\nonumber\\
 &\le\left(\frac{B_0}{\mu_2}\right)^{\dtn}
 \left(\frac{A_0^{1-(1+l_0)/L_0}B_0^{(1+l_0)/L_0}}{J_2}\right)^{1-\dtn}
 \nonumber\\
 &=\mu_2^{-\dtn}J_2^{\dtn-1}A_0^{a_0/L_0}B_0^{1/L_0}.\label{limy}
\end{align}
Indeed the power of $B_0$ here is
\[
 \dtn+(1-\dtn)\frac{1+l_0}{L_0}
 =\frac{1+\dtn a_0+(1-\dtn)l_0}{L_0}=\frac1{L_0}
\]
and the complementary power is $a_0/L_0$. Since $a_0>0$, \eqref{limx}
forces $B_0=0$ when $A_0=0$, and \eqref{limy} forces $A_0=0$ when
$B_0=0$. We already excluded both limits being zero. Thus $A_0B_0>0$.

Multiplication of \eqref{limx} and \eqref{limy} gives
\[
 \frac{P_1^2P_2^2}{p^2q^2\mu_1\mu_2}A_0B_0
 \le\mu_1^{-\dtp}\mu_2^{-\dtn}J_1^{\dtp-1}J_2^{\dtn-1}
           (A_0B_0)^{(1+a_0)/L_0}.
\]
Since $(1+a_0)/L_0=1$, cancel $A_0B_0$ and multiply by $\mu_1\mu_2$.
This yields the necessary condition
\[
 \frac{P_1^2P_2^2}{p^2q^2}\le
 \left(\frac{\mu_1}{J_1}\right)^{1-\dtp}
 \left(\frac{\mu_2}{J_2}\right)^{1-\dtn}\le K_1K_2 .
\]
For the last step, set $x_1=\mu_1/J_1$ and $x_2=\mu_2/J_2$.
Weighted arithmetic-geometric mean gives
\[
x_1^{1-\dtp}\le\dtp+(1-\dtp)x_1=K_1,\qquad
x_2^{1-\dtn}\le\dtn+(1-\dtn)x_2=K_2.
\]
Multiplying these inequalities yields the final upper bound by
$K_1K_2$. This contradicts \eqref{jointcriterion}.
There is therefore a bound independent of the solution,
\begin{equation}\label{localone}
 \int_{B_1}(u^rv^{2p}+v^su^{2q})\le\en\le C .
\end{equation}

\step{Scaling back}
If a nonzero entire pair existed, it would be positive by \cref{minimum}.
For $\rho_0>0$ let $u_{\rho_0}=\rho_0^\alpha u\circ\dil_{\rho_0}$ and
$v_{\rho_0}=\rho_0^\beta v\circ\dil_{\rho_0}$. Their equations are
\[
 -\Delta u_{\rho_0}=\rho_0^{\alpha+2-p\beta}v_{\rho_0}^p=v_{\rho_0}^p,\qquad
 -\Delta v_{\rho_0}=\rho_0^{\beta+2-q\alpha}u_{\rho_0}^q=u_{\rho_0}^q .
\]
The determinant of $\dil_{\rho_0}$ is $\rho_0^{2n}\rho_0^2=\rho_0^Q$.
By the degrees calculated after \eqref{AG}, \eqref{localone} gives
\[
 C\ge\int_{B_1}(u_{\rho_0}^rv_{\rho_0}^{2p}
                  +v_{\rho_0}^su_{\rho_0}^{2q})
   =\rho_0^{\tsc+1-Q}\int_{B_{\rho_0}}(A+B).
\]
Indeed,
$u_{\rho_0}^rv_{\rho_0}^{2p}
=\rho_0^{\alpha r+2p\beta}(u^rv^{2p})\circ\dil_{\rho_0}$
and $\alpha r+2p\beta=\tsc+1$. The second summand has the same
degree. The substitution $\eta=\dil_{\rho_0}\xi$ contributes
$\dd\xi=\rho_0^{-Q}\dd\eta$ and maps $B_1$ onto $B_{\rho_0}$.
For $\rho_0\ge1$, positivity gives
$0<\int_{B_1}(A+B)\le\int_{B_{\rho_0}}(A+B)\le C\rho_0^{Q-\tsc-1}$. 
Since $\tsc>Q$, the right-hand side tends to zero by \eqref{Tformula}, a contradiction.

\end{proof}
\section{Choice of parameters and proof of the main theorem}\label{sec:par}
\subsection{Coordinates on the exponent region}
Assume \eqref{critO} and $p\ge q$. Put
\begin{equation}\label{twz}
 t=\frac1Q,\quad w=1-S_{p,q}=\frac{pq-1}{(p+1)(q+1)},\quad
 x=\frac{p-1}{p+1},\quad y=\frac{q-1}{q+1}.
\end{equation}
The letters $x,y$ denote scalars in this section. Multiplication by the
common denominator gives
\begin{align*}
 x+y&=\frac{(p-1)(q+1)+(q-1)(p+1)}{(p+1)(q+1)}=2w,\\
 x-y&=\frac{(p-1)(q+1)-(q-1)(p+1)}{(p+1)(q+1)}=2wz.
\end{align*}
Hence
\[
 x=w(1+z),\quad y=w(1-z),\quad
 p=\frac{1+x}{1-x},\quad q=\frac{1+y}{1-y}.
\]
The assumptions give $0<t\le1/6$, $0\le z\le1$ and
\begin{align}
 0<w&\le 2t-\left(\tfrac12+2z^2\right)t^2-(2+7z)t^3
       =\frac t2 f(t,z)
,\nonumber\\
 f(t,z)&=4-(1+4z^2)t-(4+14z)t^2.\label{fbox}
\end{align}
Since $4-5/6-18/36=8/3$, we have $8/3\le f(t,z)<4$ on this range.
In particular $w<2t\le1/3$ and $0\le y\le x\le2w<2/3$.
The formulas for $\alpha,\beta$ and the four weights become
\begin{align}
 \alpha&=\frac2{w(q+1)}=\frac{1-y}{w},&
 \beta&=\frac2{w(p+1)}=\frac{1-x}{w},&
 \tsc&=\frac2w,\qquad a_0=\frac{3w}2,\label{abt}\\
 r&=\frac{2-3w}{1-y}-2=-\frac{w(1+2z)}{1-y},&
 s&=\frac{2-3w}{1-x}-2=-\frac{w(1-2z)}{1-x}.\nonumber
\end{align}
Indeed $2y-3w=-w(1+2z)$ and $2x-3w=-w(1-2z)$.
Thus $r<0$, and
\[
 1+r=\frac{1-(2+z)w}{1-y}>0,\qquad
 1+s=\frac{1-(2-z)w}{1-x}>0
\]
because $3w<1$. This establishes \eqref{rsreq}.
From \eqref{endpointindices} and $\alpha J_1=\beta+1$,
$\beta J_2=\alpha+1$ we obtain
\begin{align}
 J_1&=\frac{1-wz}{1-y},&
 J_2&=\frac{1+wz}{1-x},&
 1-\dtp&=\frac{3w}{1+x},&
 1-\dtn&=\frac{3w}{1+y} .\label{Jcoords}
\end{align}
For example, $(\beta+1)/\alpha=(1-x+w)/(1-y)$ and
$a_0(p+1)/p=(3w/2)\,2/(1+x)$. The formulas for $J_2$ and $1-\dtn$
follow by using $1-y+w=1+wz$ and $(q+1)/q=2/(1+y)$.

\subsection{Two rational functions for the free coefficients}
For each $\zeta\in\{z,-z\}$ use
\[
 x_\zeta=w(1+\zeta),\quad d_\zeta=1-w(1-\zeta),\quad
 e_\zeta=w(1+2\zeta),\quad r_\zeta=-e_\zeta/d_\zeta .
\]
A subscript $+$ means evaluation at $\zeta=z$ and a subscript $-$ means
evaluation at $\zeta=-z$. Thus $r_+=r$, $r_-=s$ and $d_\pm>0$.
Inside formulas for a single side write $d=d_\zeta$, $e=e_\zeta$.
Substitution of $m=Q-2$ and $t=1/Q$ into \eqref{coef} gives
\begin{align*}
 \frac{m-r_\zeta}{Q}&=1-2t+te/d,\\
 \frac{m^2+2}{Q(Q+2)}&=\frac{Q^2-4Q+6}{Q^2+2Q}
                         =\frac{1-4t+6t^2}{1+2t},\\
 \mathcal F(r_\zeta,P)&=(1-2t+te/d)P
                 -\frac{1-4t+6t^2}{1+2t}P^2-\frac{e^2}{4d^2}.
\end{align*}
It follows that
\begin{align}
 4(1+2t)d^2\mathcal F(r_\zeta,P)
   &=B_\zeta P-L_\zeta P^2-C_\zeta,\label{Fscaled}\\
 B_\zeta&=4(1+2t)((1-2t)d+te)d,\nonumber\\
 C_\zeta&=(1+2t)e^2,\qquad L_\zeta=4(1-4t+6t^2)d^2.\nonumber
\end{align}
Here $C_\zeta\ge0$ and
$1-4t+6t^2=(1-2t)^2+2t^2>0$.

To choose $P$, fix $H>0$ and define
\[
P=\frac{B_\zeta-C_\zeta/H}{L_\zeta}.
\]
Then $B_\zeta-L_\zeta P=C_\zeta/H$, and the numerator of the scaled
quadratic in \eqref{Fscaled} is
\[
P(B_\zeta-L_\zeta P)-C_\zeta
=C_\zeta\left(\frac{P}{H}-1\right).
\]
Consequently $P>H$ implies $\mathcal F(r_\zeta,P)>0$ whenever
$C_\zeta>0$. We choose the same trial value on both sides,
\begin{equation}\label{Htrial}
 H=1+4t+(3-9z^2)t^2,\qquad
 N_\zeta=B_\zeta H-C_\zeta,\quad D_\zeta=L_\zeta H,\quad
 P_\zeta=\frac{N_\zeta}{D_\zeta}.
\end{equation}
This $H$ is positive because $H\ge1+4t-6t^2\ge1+3t$ for $t\le1/6$.

We explain the choice of its first two terms. At $w=0$ the upper
nonzero root in \eqref{Fscaled} equals
\[
 \frac{(1+2t)(1-2t)}{1-4t+6t^2}
 =1+4t+\frac{6t^2-24t^3}{1-4t+6t^2}.
\]
More generally, write $w=\omega_0t$ with $0\le\omega_0\le2$ and put
$h=\omega_0(1+2\zeta)$. Then $e/d=ht+O(t^2)$ because
$d^{-1}-1=\omega_0(1-\zeta)t/d$. For $H_c=1+4t+ct^2$,
\begin{align*}
 (1-2t+te/d)H_c&=1+2t+(c-8+h)t^2+O(t^3),\\
 \frac{1-4t+6t^2}{1+2t}H_c^2
 &=(1-6t+18t^2+O(t^3))(1+8t+(16+2c)t^2+O(t^3))\\
 &=1+2t+(2c-14)t^2+O(t^3),\\
 e^2/(4d^2)&=h^2t^2/4+O(t^3).
\end{align*}
Thus the coefficient of $t^2$ in $\mathcal F(r_\zeta,H_c)$ is
$6-c+h-h^2/4$. It is concave as a function of $\omega_0$.
For $c=3-9z^2$ its values at $0$ and $2$ are respectively
$3+9z^2$ and $4+5z^2$, since $2(1+2\zeta)-(1+2\zeta)^2=1-4z^2$.
This motivates the choice in \eqref{Htrial}. The proof for the whole
interval $0<t\le1/6$ below uses exact polynomial identities.

Define the following polynomials for the two signs:
\begin{equation}\label{Gside}
 G_{1,\zeta}=N_\zeta-D_\zeta H,\qquad
 G_{2,\zeta}=d_\zeta N_\zeta-2e_\zeta D_\zeta,\qquad
 G_{3,\zeta}=d_\zeta-e_\zeta.
\end{equation}
The third polynomial equals $1-(2+\zeta)w$ and was already seen to be
positive. We include it in the finite check to keep all conditions
together. Since $D_\zeta>0$,
\begin{equation}\label{fromsigns}
 P_\zeta-H=\frac{G_{1,\zeta}}{D_\zeta},\qquad
 P_\zeta+2r_\zeta=\frac{G_{2,\zeta}}{d_\zeta D_\zeta},\qquad
 1+r_\zeta=\frac{G_{3,\zeta}}{d_\zeta}.
\end{equation}
Moreover,
\begin{align}
 4(1+2t)d_\zeta^2\mathcal F(r_\zeta,P_\zeta)
 &=P_\zeta(B_\zeta-L_\zeta P_\zeta)-C_\zeta\nonumber\\
 &=C_\zeta(P_\zeta/H-1)=\frac{C_\zeta G_{1,\zeta}}{D_\zeta H}.\label{residual}
\end{align}
This proves the required strict inequalities when the three polynomials
are positive and $e_\zeta\ne0$. We treat the 
vanishing of $e_\zeta$
after proving the strict joint inequality.

\subsection{Reduction of the joint inequality to a polynomial}
Take $P_1=P_+$ and $P_2=P_-$ provisionally. Substitution of
\eqref{Jcoords} into the definition of $K_1$ in \cref{suff} gives
\begin{align*}
 K_1&=1+(1-\dtp)\left(\frac{r+P_+}{J_1}-1\right)\\
 &=1+\frac{3w}{1+x}
    \frac{(1-y)P_+-w(1+2z)-(1-wz)}{1-wz}
 =1+\frac{3w[(1-y)P_+-(1+x)]}{(1+x)(1-wz)} .
\end{align*}
Here $w(1+2z)+(1-wz)=1+x$. Using
$w(1-2z)+(1+wz)=1+y$ in the other expression gives
\begin{align*}
 K_2&=1+\frac{3w}{1+y}
    \frac{(1-x)P_--w(1-2z)-(1+wz)}{1+wz}
 =1+\frac{3w[(1-x)P_--(1+y)]}{(1+y)(1+wz)}.
\end{align*}
Define
\begin{align}
 k_\zeta&=(1+x_\zeta)(1-w\zeta),&
 U_\zeta&=k_\zeta D_\zeta+3w[d_\zeta N_\zeta-(1+x_\zeta)D_\zeta],\nonumber\\
 I_\zeta&=(1-x_\zeta)N_\zeta(1-w\zeta),&
 O_\zeta&=k_\zeta U_\zeta .\label{polydefs}
\end{align}
Thus $K_1=U_+/(k_+D_+)$ and $K_2=U_-/(k_-D_-)$.
The numbers $k_\pm$ are positive by $w<1/3$. When the signs in
\eqref{fromsigns} are positive, $\mu_i,J_i$ are positive, so $K_1,K_2>0$.

For $\lambda_0=k_+/k_->0$, the identity
\[
 \lambda_0 K_1+\lambda_0^{-1}K_2-2\sqrt{K_1K_2}
   =\big(\sqrt{\lambda_0 K_1}-\sqrt{\lambda_0^{-1}K_2}\big)^2\ge0
\]
shows that a sufficient condition for \eqref{jointcriterion} is
\begin{equation}\label{strongAM}
 2\frac{P_+P_-}{pq}>\frac{k_+}{k_-}K_1+\frac{k_-}{k_+}K_2.
\end{equation}
This choice cancels the two denominators without squaring their
numerators. More precisely, $pq=(1+x)(1+y)/[(1-x)(1-y)]$ gives
\begin{align*}
 k_+k_-D_+D_-\frac{P_+P_-}{pq}
 &=(1-x)(1-y)N_+N_-(1-wz)(1+wz)=I_+I_-,\\
 k_+k_-D_+D_-\frac{k_+}{k_-}K_1
 &=k_+^2 D_+D_-\frac{U_+}{k_+D_+}=O_+D_-,\\
 k_+k_-D_+D_-\frac{k_-}{k_+}K_2
 &=k_-^2 D_+D_-\frac{U_-}{k_-D_-}=O_-D_+.
\end{align*}
All factors cleared are strictly positive. Hence \eqref{strongAM} is
equivalent to the single polynomial inequality
\begin{equation}\label{Gjoint}
 G_4=2I_+I_- - O_+D_- - O_-D_+>0 .
\end{equation}

\subsection{An exact finite verification on the full parameter region}
\begin{lemma}\label{signlemma}
On the set $0<t\le1/6$, $0\le z\le1$, $0<w\le t f(t,z)/2$, the six
polynomials in \eqref{Gside} and the polynomial in \eqref{Gjoint}
are strictly positive.
\end{lemma}
\begin{proof}
We give the change of variables, the integer coefficient formula and the
finite calculation. The complete code in \cref{app:code} performs exactly
the sums in this proof.

\step{Mapping the varying upper bound on $w$ to a fixed interval}
Write $\lambda=2w/(tf(t,z))$. Then $0<\lambda\le1$, including equality
at the boundary of \eqref{critO}. For any of the seven polynomials write
$G(t,w,z)=\sum_{ijk}g_{ijk}t^iw^jz^k$ and $n_w=\deg_w G$. Define
\begin{align}
 \widehat G(t,\lambda,z)
 &=2^{n_w}G(t,tf(t,z)\lambda/2,z)\nonumber\\
 &=\sum_{ijk}2^{n_w-j}g_{ijk}t^{i+j}\lambda^jz^k f(t,z)^j
 =\sum_{ijk}\widehat g_{ijk}t^i\lambda^j z^k .\label{gsub}
\end{align}
Every coefficient is an integer. For an explicit expansion set
$\boldsymbol a=(a_0,a_1,a_2,a_3,a_4)$, with nonnegative integer entries
summing to $j$. Because
$f=4-t-4tz^2-4t^2-14t^2z$, the term of $f^j$ indexed by $\boldsymbol a$
is
\[
 \frac{j!}{a_0!a_1!a_2!a_3!a_4!}
 4^{a_0}(-1)^{a_1}(-4)^{a_2+a_3}(-14)^{a_4}
 t^{a_1+a_2+2a_3+2a_4}z^{2a_2+a_4}.
\]
Multiplying by $2^{n_w-j}g_{ijk}t^{i+j}\lambda^jz^k$ and adding equal
monomials gives the coefficients $\widehat g_{ijk}$ without division
by a parameter.

\step{Clearing three positive denominators}
Let $(d_t,d_\lambda,d_z)$ denote the separate degrees of $\widehat G$
before the next substitution. For $z>0$ set
\[
 X=\frac1{6t}-1,\qquad Y=\frac1\lambda-1,\qquad Z=\frac1z-1 .
\]
All three variables are nonnegative. Put
\begin{align}
 \widetilde G(X,Y,Z)
 &=[6(1+X)]^{d_t}(1+Y)^{d_\lambda}(1+Z)^{d_z}
       \widehat G\left(\frac1{6(1+X)},\frac1{1+Y},\frac1{1+Z}\right)\nonumber\\
 &=\sum_{ijk}\widehat g_{ijk}\,6^{d_t-i}
       (1+X)^{d_t-i}(1+Y)^{d_\lambda-j}(1+Z)^{d_z-k}.
       \label{gtrans}
\end{align}
By the binomial theorem the coefficient of $X^aY^bZ^c$ is
\begin{equation}\label{binsum}
 C_{abc}
 =\sum_{ijk}\widehat g_{ijk}\,6^{d_t-i}
       \binom{d_t-i}{a}\binom{d_\lambda-j}{b}\binom{d_z-k}{c}.
\end{equation}
A binomial coefficient with lower index above its upper index is zero.
Thus $C_{abc}\ge0$ for all indices and $C_{000}>0$ suffice to prove
$G>0$ for positive $z$. Indeed,
\[
\widetilde G(X,Y,Z)=\sum_{a,b,c}C_{abc}X^aY^bZ^c
\]
is then positive for every $X,Y,Z\ge0$, because its constant term is
strictly positive. The prefactor removed in \eqref{gtrans} is also
strictly positive, so the sign of $\widetilde G$ is the sign of
$\widehat G$, and the substitution in \eqref{gsub} has a positive
factor $2^{n_w}$.

\step{The face $z=0$}
There is no need to infer strict positivity from a limit of positive
values. In \eqref{gtrans} only the terms $k=0$ contribute to $Z^{d_z}$.
Its coefficient polynomial is exactly
\[
 [Z^{d_z}]\widetilde G
 =[6(1+X)]^{d_t}(1+Y)^{d_\lambda}
      \widehat G\left(\frac1{6(1+X)},\frac1{1+Y},0\right).
\]
It has nonnegative coefficients once \eqref{binsum} is checked, and
its constant coefficient is $C_{00d_z}$. Strict positivity of this
coefficient proves the assertion at $z=0$. More explicitly, with $X,Y$
fixed,
\[
\widehat G(t,\lambda,0)
=\lim_{Z\to\infty}(1+Z)^{-d_z}
\widetilde G(X,Y,Z)
=[Z^{d_z}]\widetilde G(X,Y,Z).
\]
The last polynomial has nonnegative coefficients in $X,Y$ and constant
coefficient $C_{00d_z}>0$, so it is strictly positive on the face
$z=0$.

\step{Integer calculation}
For each of the seven input polynomials the following are the separate
degrees of $\widehat G$, the number of nonzero coefficients of
$\widetilde G$, the number of negative coefficients, and the two
coefficients needed for strict positivity. The two longer integers are
given below the table.
The calculation uses exact integer arithmetic only. A run is accepted only when the printed number of negative coefficients is zero for all seven polynomials and both strict coefficients are positive.
\begin{center}
\small
\setlength{\tabcolsep}{5pt}
\begin{tabular}{@{}lcrrrr@{}}
\toprule
Input & $(d_t,d_\lambda,d_z)$ & Nonzero & Negative & $C_{000}$ & $C_{00d_z}$\\
\midrule
$G_{1,+}$ & $(12,2,10)$ & 363 & 0 & 9835831296 & 2183912928\\
$G_{1,-}$ & $(12,2,10)$ & 363 & 0 & 232906752 & 2183912928\\
$G_{2,+}$ & $(13,3,11)$ & 672 & 0 & 170272751616 & 120191534208\\
$G_{2,-}$ & $(13,3,11)$ & 672 & 0 & 125172449280 & 120191534208\\
$G_{3,+}$ & $(3,1,3)$ & 32 & 0 & 144 & 164\\
$G_{3,-}$ & $(3,1,3)$ & 32 & 0 & 336 & 164\\
$G_4$ & $(32,8,28)$ & 8294 & 0 & $C_*$ & $C_{**}$\\
\bottomrule
\end{tabular}
\end{center}
\[
 C_*=415958699447226109117071360,\qquad
 C_{**}=13903824839409441936506880.
\]
As a check on the transformation, $G_{3,+}=1-(2+z)w$ has
$\widehat G_{3,+}=2-(2+z)tf(t,z)\lambda$. At $t=1/6$, $\lambda=z=1$
we have $f=8/3$ and $6^3(2-3\cdot(8/3)/6)=144$. At $z=0$ we obtain
$f=4-1/6-4/36=67/18$ and $6^3(2-2\cdot(67/18)/6)=164$.
For the general computation the sums in \eqref{binsum} can be taken
one axis at a time. For example the first step replaces each
$\widehat g_{ijk}$ by its contributions
$\widehat g_{ijk}\binom{d_\lambda-j}{b}$ at $(i,b,k)$ for
$0\le b\le d_\lambda-j$. The next step uses $\binom{d_z-k}{c}$ at
$(i,b,c)$. The last step uses $6^{d_t-i}\binom{d_t-i}{a}$ at $(a,b,c)$.
These three finite sums give exactly \eqref{binsum}. The table and the
two strict coefficient tests prove the lemma.
\end{proof}

\subsection{Completion of the proof, including the endpoints}
\begin{proof}[Proof of \cref{thmO}]
Order $p\ge q$ by exchanging the two equations if necessary.
The assumption \eqref{critO} implies \eqref{fbox}. We verified
\eqref{rsreq} after \eqref{abt}. By \cref{signlemma} and
\eqref{fromsigns}, $P_\zeta>H>0$ and $P_\zeta+2r_\zeta>0$ on both
sides. By \eqref{Gjoint} and \eqref{strongAM},
\[
 \frac{P_+P_-}{pq}>
 \frac12\left(\frac{k_+}{k_-}K_1+\frac{k_-}{k_+}K_2\right)
 \ge\sqrt{K_1K_2}>0 .
\]
Squaring gives \eqref{jointcriterion}. If both $e_\zeta$ are nonzero,
then \eqref{residual} gives both strict inequalities for $\mathcal F$
in \eqref{posreq}, and \cref{suff} applies.

The only possible vanishing is \(e_-=w(1-2z)=0\), which means \(z=1/2\).
Here \(s=0\), \(C_-=0\), and the provisional value
\(R_-:=P_-=B_-/L_-\) is a root of \(\mathcal F(0,\cdot)\). The sign
lemma still gives \(R_->H>0\). Keep \(P_1=P_+\) fixed and choose
\(P_2=R_--\epsilon\) with \(0<\epsilon<R_--H\). Then
\(P_2>H>0\), \(P_2+2s=P_2>0\), and \eqref{Fscaled} gives
\[
 4(1+2t)d_-^2\mathcal F(0,P_2)
   =P_2(B_--L_-P_2)=P_2L_-\epsilon>0 .
\]
The joint inequality is preserved by continuity. Define
\[
 \mathscr D(P)=P_+^2P^2-p^2q^2K_1
 \left[\dtn+(1-\dtn)\frac{P}{J_2}\right].
\]
All quantities are finite and \(J_2>0\), so \(\mathscr D\) is continuous.
At the provisional value \(R_-\), \eqref{Gjoint} and the positivity of
the cleared denominators give \(\mathscr D(R_-)>0\). Hence there is
\(\epsilon_0>0\) such that \(\mathscr D(R_--\epsilon)>0\) for
\(0<\epsilon<\epsilon_0\). Taking
\(\epsilon<\min\{\epsilon_0,R_--H\}\) preserves the joint criterion and
all four strict inequalities in \eqref{posreq}. Thus \cref{suff} applies
on this slice as well. All quantities used to choose $\epsilon$ depend
only on the fixed exponent parameters, not on the local solution.
At $z=0$ the two weights coincide, and the strictness is provided by
the coefficient $C_{00d_z}$ in \cref{signlemma}. At $z=1$ we have
$q=1$ and $p>1$, $y=0$, $r=-3w$ and $s=w/(1-2w)$. Here
$r>-1$ because $3w<1$, and $s>0$. The interpolation weights
$\dtp=(s+1)/p$ and $\dtn=1-3w$ remain in $(0,1)$ by \eqref{thetas}.
The calculations involve no division by $q-1$. Thus this endpoint and
the exchanged endpoint $p=1<q$ are included. Equality in \eqref{critO}
corresponds to $Y=0$ in \eqref{gtrans}. The strictly positive constant
coefficients still apply there, including at $Q=6$ where $X=0$.
Finally \eqref{simpleproof} proves the implication from \eqref{fourQ}
to \eqref{critO}. This proves both assertions.
\end{proof}

\begin{remark}[The excluded linear pair]
The definition of $z$ requires $pq>1$. For completeness, if $p=q=1$,
then $w=u+v$ solves $-\Delta w=w$. A nonzero nonnegative $w$ is
positive by the argument of \cref{minimum}. Choose a nonzero $\phi\in C_c^\infty(B_1)$ and set $\phi_R=\phi\circ\dil_{1/R}$. Testing with $\phi_R^2/w$ gives
\[
 \int \phi_R^2=\int |\nabla\phi_R|^2-
 \int\left|\nabla\phi_R-\frac{\phi_R}{w}\nabla w\right|^2
 \le \int|\nabla\phi_R|^2 .
\]
Thus $R^Q\int\phi^2\le R^{Q-2}\int|\nabla\phi|^2$, a contradiction as $R\to\infty$.
\end{remark}

\appendix
\section{Reproducible integer verification for Theorem 1.1}\label{app:code}
The following complete program requires Python 3 and SymPy. The functions
\texttt{side}, \texttt{substitute} and \texttt{expand\_axis} implement
\eqref{Gside} and \eqref{polydefs}, \eqref{gsub}, and the one-variable
sums in \eqref{binsum}, respectively. The dictionary keys in
\texttt{substitute} are the powers of $(t,\lambda,z)$ after substitution.
The middle slot initially holds the old power of $w$, which becomes the
power of $\lambda$. The variable \texttt{h} in \texttt{side} is the signed
parameter $\zeta$. The array returned by this function is
$(G_{1,\zeta},G_{2,\zeta},G_{3,\zeta},I_\zeta,O_\zeta,D_\zeta)$.
All polynomial operations use $\mathbb Z$, and the subsequent sums use
integers of unrestricted precision. A missing coefficient has value zero.
The program prints the two strict coefficients as integers and terminates
with an error if any of the three sign tests fails.
\begin{Verbatim}[fontsize=\footnotesize,baselinestretch=0.97]
"""Exact integer checks for Theorem 1.1. Run with Python 3 and SymPy."""
from collections import defaultdict
from math import comb
from sympy.polys.rings import ring
from sympy.polys.domains import ZZ

R, t, w, z = ring("t,w,z", ZZ)
H = 1 + 4*t + (3 - 9*z*z)*t*t
f = 4 - (1 + 4*z*z)*t - (4 + 14*z)*t*t

def side(h):
    x = w*(1+h)
    d = 1 - w*(1-h)
    e = w*(1+2*h)
    B = 4*(1+2*t)*((1-2*t)*d + t*e)*d
    C = (1+2*t)*e**2
    L = 4*(1-4*t+6*t*t)*d**2
    N, D = B*H-C, L*H
    k = (1+x)*(1-w*h)
    U = k*D + 3*w*(d*N-(1+x)*D)
    I, O = (1-x)*N*(1-w*h), k*U
    return [N-D*H, d*N-2*e*D, d-e, I, O, D]

def substitute(G):
    n = int(G.degree(w))
    total = R.zero
    for j in range(n+1):
        terms = {(i+j,j,k): c for (i,h,k),c in G.items() if h == j}
        total += 2**(n-j) * R.from_dict(terms) * f**j
    return {key: int(c) for key,c in total.items() if c}
def expand_axis(A, axis, degree, base):
    out = defaultdict(int)
    for key, value in A.items():
        j = degree - key[axis]
        for i in range(j+1):
            dest = key[:axis] + (i,) + key[axis+1:]
            out[dest] += value * base**j * comb(j,i)
    return {key: c for key,c in out.items() if c}

def verify(name, G):
    A = substitute(G)
    degrees = tuple(max(key[i] for key in A) for i in range(3))
    for i,base in ((1,1), (2,1), (0,6)):
        A = expand_axis(A, i, degrees[i], base)
    bad = sum(c < 0 for c in A.values())
    origin = A.get((0,0,0), 0)
    endpoint = A.get((0,0,degrees[2]), 0)
    print(name, degrees, len(A), bad, origin, endpoint)
    if bad or origin <= 0 or endpoint <= 0:
        raise ArithmeticError(name)

if __name__ == "__main__":
    plus, minus = side(z), side(-z)
    for name, values in (("+",plus), ("-",minus)):
        for j in range(3):
            verify(name+str(j+1), values[j])
    joint = 2*plus[3]*minus[3] - plus[4]*minus[5] - minus[4]*plus[5]
    verify("joint", joint)
    print("all seven exact sign checks passed")
\end{Verbatim}
\section*{\centering Declarations}
\newcommand{\statement}[1]{\par\smallskip\noindent\textbf{#1}\enspace}
\statement{Funding} Jialin Wang was supported by the Jiangxi Provincial Natural Science Foundation (Grant No.~20242BAB26003). Shuijin Zhang was supported by the Science and Technology Research Project of Jiangxi Provincial Department of Education (Grant No.~GJJ2401103) and the Special Project for the Training of Early-Career Young Scientific and Technological Talents in Jiangxi Province (Grant No.~20252BEJ730255).
\statement{Author Contribution} Both authors contributed equally to the mathematical analysis, calculations, and preparation of the manuscript.
\statement{Conflict of Interest} The authors declare that they have no conflict of interest between each other.
\statement{Data Availability Statement} All of the data for the research is included in the manuscript.
\statement{Declaration of AI Use} Through joint discussions, the authors developed the research ideas, the proof strategy, and the overall framework of this study. The authors used artificial intelligence (AI) to assist in deriving some of the formulas. They take full responsibility 
for the entire content of the manuscript.
\par\bigskip
\begin{minipage}{\linewidth}\small
\textsc{Department of Mathematics, Gannan Normal University, Ganzhou, Jiangxi 341000, People's Republic of China}\par
\textit{Email address:} \href{mailto:zhangshuijin@gnnu.edu.cn}{\texttt{zhangshuijin@gnnu.edu.cn}} (S.~Zhang)\par

\textit{Email address:} \href{mailto:1260701013@gnnu.edu.cn}{\texttt{1260701013@gnnu.edu.cn}} (J.~Chen)\par

\textit{Email address:} \href{mailto:wangjialin@gnnu.edu.cn}{\texttt{wangjialin@gnnu.edu.cn}} (J.~Wang)\par

\textit{Email address:} \href{mailto:1260701004@gnnu.edu.cn}{\texttt{1260701004@gnnu.edu.cn}} (T.~Zhong)\par

\end{minipage}
\end{document}